\documentclass[11pt,reqno]{amsart}
\usepackage[T1]{fontenc}
\usepackage{lmodern}
\usepackage[letterpaper,margin=1in]{geometry}
\usepackage{amsmath,amssymb,amsthm,mathtools,booktabs,array}
\usepackage[expansion=false]{microtype}
\usepackage[hidelinks,pdftitle={Potential density for hyper-Kahler fourfolds and varieties of lines on cubic fourfolds},pdfauthor={Ze Xu}]{hyperref}

\newtheorem{theorem}{Theorem}[section]
\newtheorem{lemma}[theorem]{Lemma}
\newtheorem{proposition}[theorem]{Proposition}
\newtheorem{corollary}[theorem]{Corollary}
\theoremstyle{definition}
\newtheorem{definition}[theorem]{Definition}
\theoremstyle{definition}

\theoremstyle{plain}

\theoremstyle{remark}

\newcommand{\Q}{\mathbb Q}
\newcommand{\C}{\mathbb C}
\newcommand{\Z}{\mathbb Z}
\newcommand{\Pj}{\mathbb P}

\newcommand{\End}{\operatorname{End}}
\newcommand{\Alb}{\operatorname{Alb}}

\newcommand{\NS}{\operatorname{NS}}

\newcommand{\ra}{\dashrightarrow}

\newcommand{\ord}{\operatorname{ord}}
\newcommand{\rank}{\operatorname{rank}}
\newcommand{\Spec}{\operatorname{Spec}}

\title[Potential density for hyper-K\"ahler fourfolds]{Potential density for hyper-K\"ahler fourfolds}

\author{Ze Xu}

\date{December 26, 2026}

\begin{document}
\raggedbottom
\setlength{\emergencystretch}{3em}

\begin{abstract}
Let $k$ be a field of characteristic zero and let $Y/k$ be a hyper-K\"ahler fourfold admitting a dominant rational self-map of degree greater than one and a covering Lagrangian family of abelian surfaces. We prove that, after a finite extension, either there exists an isotropic surface in $Y$ geometrically birational to an abelian surface, admitting a Zariski-dense forward orbit, or $Y$ has a rational Lagrangian fibration. 
Consequently, if $b_2(Y)\ge5$, then $Y$ has potentially dense rational points. 
As an application, we prove potential density for the Fano variety of lines of every smooth cubic fourfold.
\end{abstract}

\maketitle

\section{Introduction}\label{sec:main}

Let $k$ be a field of characteristic zero. A variety $V$ over $k$ has
\emph{potentially dense rational points}, if $V(K)$ is Zariski dense in $V_K$ for some
finite extension $K/k$. Campana's conjecture \cite{CampanaSpecial}
implies potential density for all smooth projective varieties with
trivial canonical bundle over number fields. 
By a hyper-K\"ahler variety, we mean a smooth projective variety
whose complex realization over a finitely generated field of
definition is irreducible holomorphic symplectic.
In this paper, we study potential density for hyper-K\"ahler fourfolds over arbitrary fields of characteristic zero. 

First, we introduction a birationally geometric notion for hyper-Kähler varieties.
\begin{definition}
Let $Y/k$ be a hyper-K\"ahler variety of dimension $2n$. A
\emph{covering Lagrangian abelian family} on $Y$ consists, over some
finite extension $K/k$, of a projective torsor $\mathcal S\to B$
under an abelian scheme of relative dimension $n$, with $B$ smooth
and geometrically integral of dimension $n$, and a dominant
generically finite rational map $\mathcal S\ra Y_K$, 
whose general fibers over $B$ have isotropic image in $Y_K$.
\end{definition}
This notion is motivated by covering families of genus-one curves
on K3 surfaces, which exist for every projective K3 surface in
characteristic zero (see \cite{BTK3} and
\cite[Chapter~13, Corollary~2.2]{HuybrechtsK3}).
Clearly, this is much weaker than a Lagrangian fibration. 
When $n=2$, we call it a covering Lagrangian abelian-surface family.

Generally, we conjecture that every hyper-K\"ahler variety over a field of characteristic zero admits a covering Lagrangian abelian family. This is closely related to, but different from Macrì's conjecture, recorded by Amerik and Campana
\cite[Section~4.1, footnote~3]{AC00}, which predicts that every projective hyper-K\"ahler complex manifold is covered by Lagrangian submanifolds.

Our main result can be stated as follows.
\begin{theorem}\label{thm:universal}
Let $k$ be a field of characteristic zero and $Y/k$ a hyper-K\"ahler
fourfold with a dominant rational self-map $f$ of degree greater
than one. Suppose that $Y$ has a covering Lagrangian abelian-surface family.
Then, after some finite extension of $k$, at least one of the following holds:
\begin{enumerate}
\item There exists an isotropic surface $Z\subset Y$, geometrically
birational to an abelian surface, such that
$\bigcup_{i\ge0} f^i(Z)$ is Zariski dense in $Y$.
\item $Y$ admits a rational Lagrangian fibration.
\end{enumerate}
In particular, if $b_2(Y)\ge5$, then $Y$ has potentially dense rational points.
\end{theorem}

For K3 surfaces over number fields, Bogomolov and Tschinkel \cite{BTK3}
proved potential density in the presence of an elliptic fibration
or an infinite automorphism group. More recently, Gvirtz-Chen, Huang,
Ji and Xie \cite[Theorem~1.2]{GHJX} proved the potential Hilbert
property for K3 surfaces admitting a geometric automorphism of
positive entropy, a strengthening of potential density in this case.

In higher dimensions, Hassett and Tschinkel \cite{HTSymmetric}
obtained potential density for sufficiently large symmetric powers of arbitrary K3 surfaces.
Potential density for generalized Kummer varieties follows easily from their
domination by abelian varieties. Recently, in \cite{XuKummer}, the author proved
a stronger result: for any abelian surface over a finitely generated
field of characteristic zero, a single finite extension suffices for the
Hilbert property of all its associated generalized Kummer varieties.
Gong \cite[Theorem~4.7 and Remark~4.8]{Gong} established potential
density for hyper-K\"ahler varieties with $b_2\ge5$ admitting a rational
Lagrangian fibration.\footnote{Although stated over number fields,
the proof of Gong's theorem applies over finitely generated fields of
characteristic zero: the geometric descent in Theorem~4.7 is unchanged,
and the nondegenerate points needed in Theorem~2.11 exist by
\cite[Theorem~3.10]{LaiNakahara}. The general case follows by descent
to a finitely generated subfield.}

Our main application concerns the Fano variety of lines of a smooth
cubic fourfold. Previously, Amerik and Campana \cite[Proposition~4.8]{AC}
proved potential density in geometric Picard rank one over uncountable
fields. Over number fields, Amerik and Voisin \cite{AV} proved
potential density for sufficiently general cubic fourfolds, subject
to a genericity condition of Terasoma type, by means of an
$\ell$-adic Abel--Jacobi invariant and the iterates of surfaces of
lines in three-nodal hyperplane sections. Amerik, Bogomolov and
Rovinsky \cite[Theorem~3.11]{ABR} subsequently gave a proof using
local dynamics under the weaker assumption that the geometric
Picard rank is one. They asked whether this last assumption
could be removed \cite[Remark~3.12]{ABR}. 
Hassett and Tschinkel \cite[Remark~32]{HTFlops}
treat certain special cubics using birational automorphisms.
The cases admitting a rational Lagrangian fibration follow from
Gong's theorem \cite[Theorem~4.7]{Gong}.

As an application of Theorem~\ref{thm:universal}, we deduce the result for arbitrary smooth cubic fourfolds.
\begin{theorem}\label{thm:main}
Let $X\subset\Pj^5_k$ be any smooth cubic fourfold.
Then its Fano variety $F(X)$ of lines has potentially dense rational points.
\end{theorem}

\begin{corollary}\label{cor:LLSvS}
If moreover $X_{\bar k}$ contains no plane, the associated
Lehn--Lehn--Sorger--van Straten eightfold $Z(X)$ has potentially
dense rational points.
\end{corollary}

When $X$ contains a geometric plane, the Beauville--Donagi lattice
\cite[Proposition~6]{BD} supplies an isotropic class on $F(X)$.
The proof of \cite[Corollary~4.9]{Gong} then gives potential density
without an appeal to Meyer's theorem.
For the plane-free case, we establish the following geometric result.

\begin{theorem}\label{thm:geom}
Let $X$ be a smooth geometrically plane-free cubic fourfold.
Then after some finite extension, there exists a smooth
geometrically integral surface $B$ of hyperplane sections with exactly
three ordered ordinary nodes and a smooth projective family of
genus-two curves $\mathcal C\to B$ obtained by normalizing the
direction curves at the first node. The rational residual-line evaluation
\[
 \operatorname{Pic}^2(\mathcal C/B)\ra F(X)
\]
is dominant and generically finite and is birational onto an
isotropic surface on general fibers.
\end{theorem}
\bigskip
\paragraph{\textbf{Outline of proof.}}
We replace the Abel--Jacobi invariant of Amerik and Voisin \cite{AV}
by an intrinsic $\ell$-adic class from transcendental cohomology.
The tangent space of its annihilating abelian subvariety lies in
the radical of the pulled-back symplectic form. Nondegeneracy
thus gives generic full Albanese support without simplicity.
Arithmetic specialization preserves full support on suitable closed
members; covariance then makes their successive images birational
to isogenous abelian surfaces and forces periodic returns to have
full ambient degree (Sections~\ref{sec:proj}--\ref{sec:dyn}).

Unlike \cite{ABR}, we use proper orbit closures to produce fibrations
rather than exclude them by Picard rank one. Maximal generic
restriction degrees confine the inverse classes to one member,
giving a rational quotient with birational base dynamics, to which
Amerik--Campana's argument \cite[Proposition~3.1]{AC} applies.
Otherwise, Hilbert irreducibility makes a regular inverse fiber
a single Galois orbit over the residue field, and $p$-adic interpolation
\cite{AmerikNonpreper,Poonen} puts one predecessor, hence the whole
fiber, in the orbit closure. This yields a non-preperiodic surface
with full return degree on its stabilized components. In dimension
four, proper components are non-uniruled divisors. Full return
degree makes them totally invariant, ruling out bigness, while
non-uniruledness excludes negative Beauville--Bogomolov square.
These isotropic divisors yield Lagrangian fibrations on birational
models.

We also construct the three-nodal sections of \cite{AV} on every
fixed plane-free cubic. On the Hessian rank locus (cf. \cite{BFP,NO}),
the discriminant degree exceeds the contribution of coincident
factors, giving a direction curve of two integral plane cubics,
at least one singular. Moving the center on the fixed cubic
gives an integral direction curve on a smooth quadric with exactly
two nodes, hence a genus-two normalization. The residual-line
construction gives the abelian models, and a differential argument
proves that they cover $F(X)$
(Sections~\ref{sec:hessian}--\ref{sec:simp} and Appendix~\ref{app:degenerations}).

\paragraph{\textbf{Organization of paper.}}
Section~\ref{sec:proj} develops the intrinsic first class and its
specialization. Section~\ref{sec:dyn} proves Theorem~\ref{thm:universal}.
Section~\ref{sec:hessian} constructs a boundary point on the fixed cubic;
Section~\ref{sec:simp} uses it to construct the covering family and
complete the applications. Appendix~\ref{app:degenerations} contains
the local smoothing calculations.
\bigskip
\section{Transcendental classes and Albanese support}\label{sec:proj}
\bigskip
In this section, we show that, over a finitely generated field, closed members of full
Albanese support are dense in the base of a covering Lagrangian
abelian family. We attach a first Hochschild--Serre class to
isotropic subvarieties using the transcendental part of $H^2(Y)$
and define its support by an Albanese quotient. Nondegeneracy of the symplectic form gives generic full support;
specialization preserving the joint Galois image gives full support
on suitable closed members.

Throughout the general argument, $k/\Q$ is finitely generated,
$\bar k\hookrightarrow\C$ is fixed, and $Y$ is a hyper-K\"ahler variety of dimension $2n$. 
We use the geometric N\'eron--Severi group, unchanged by algebraically closed extensions,
and write $\sigma$ for a generator of $H^0(Y,\Omega_Y^2)$ over $k$,
viewed over $\C$. We use continuous rational $\ell$-adic cohomology,
view Galois representations as lisse sheaves, and choose compatible
complex embeddings of function fields. All constructions commute with
finite extensions. Data over any characteristic-zero field descend
to a finitely generated subfield, and Zariski density persists under
extension of scalars.

For a smooth projective hyper-K\"ahler model $Y'$ birational to
$Y_\C$, the strict transform of a very ample $L'$ descends to
$L$ on $Y$ after finite extension: $\operatorname{Pic}^0(Y)=0$
and the geometric Picard group is invariant under algebraically
closed extension. The birational identification in codimension one gives
\[
 \bigoplus_{j\ge0}H^0(Y,L^j)\otimes_k\C
 \cong\bigoplus_{j\ge0}H^0(Y',L'^{\,j}).
\]
Choose bases through a generating degree of the complex section ring.
Faithful base change gives finite generation over $k$; taking
$\operatorname{Proj}$ descends $Y'$ and its birational map. The same
Picard argument descends divisor classes with geometric effectivity
and nefness. For a fibration, descend the pullback of an ample line
bundle on the base and its surjective evaluation map, then take Stein
factorization. No openness of nefness is needed. Other varieties
descend by finite presentation.

\subsection{The intrinsic first class}

\begin{lemma}[Transcendental similitude]\label{lem:similitude}
Put $T=\NS(Y_{\C})_\Q^\perp\subset H^2(Y_\C,\Q)$, with respect
to the Beauville--Bogomolov form $q$. For a dominant rational
self-map $f$ of $Y$, the restriction $u=f^*|_T$ is a Hodge
automorphism, and there is a positive integer $m$ such that
\[
 q(ux,uy)=m q(x,y),\qquad \deg f=m^n.
\]
Every eigenvalue of $u$ has modulus $\sqrt m$; the minimal
polynomial of $u^r$ over $\Q$ is irreducible for every $r>0$.
\end{lemma}
\begin{proof}
By Lefschetz $(1,1)$ and nondegeneracy of $\NS_\Q$, the polarizable
Hodge structure $T$ has no rational $(1,1)$-classes. Every nonzero
Hodge summand therefore contains the $(2,0)$-line, so $T$ is simple.
The extra degree-two cohomology of a graph resolution $(p,q')$
by smooth blowups is algebraic. By simplicity,
$(q')^*x=p^*ux$ for $x\in T$ and $u(T)\subset T$.
Dominance gives invertibility. Fujiki's relation and the projection formula give
$q(ux,ux)^n=(\deg f)q(x,x)^n$.
Factoring the difference of the $n$th powers and polarizing, and writing
$u\sigma=\lambda\sigma$, we find $m=|\lambda|^2$.
As $m$ is rational and $m^n=\deg f$, it is a positive integer.

Changing the sign of $q$ on the real $(1,1)$-part of $T$ gives
a positive Hodge metric for which $m^{-1/2}u$ is an isometry.
Finally $\End_{\rm HS}(T)$ is a division algebra, and its action on
$T^{2,0}$ embeds it in $\C$. It is thus a number field;
the minimal polynomial of each $u^r$ is irreducible.
\end{proof}

Since $f^*\sigma=\lambda\sigma$, the nondegeneracy of $\sigma$
makes $f$ \'etale on its regular domain. Write $D=\deg f=m^n>1$.
We specify when $\dim Y=4$.

\begin{proposition}[Intrinsic class and covariance]\label{prop:cov}
Let $T_\ell\subset H^2(Y_{\bar k},\Q_\ell)$ be the transcendental
summand and $W=T_\ell^\vee$. Here the dual of an endomorphism
$u$ means the transpose $u^\vee(\phi)=\phi\circ u$, not its
inverse transpose. The inclusion $T_\ell\hookrightarrow
H^2(Y_{\bar k},\Q_\ell)$ determines a unique class
\[
 \eta\in H^2(Y,W)/\operatorname{im}H^2(k,W).
\]
On a graph resolution as above,
$(q')^*\eta=(1\otimes u^\vee)p^*\eta$ modulo base classes.

For a rational map $a:M\ra Y$ from a smooth projective
geometrically integral variety, there is a canonical rational
pullback $\eta_a$ in the analogous quotient for $M$. If the
image is isotropic, it determines a canonical class
\[
 \gamma_a\in H^1(k,H^1(M_{\bar k},\Q_\ell)\otimes W).
\]
For a rational map $b:N\ra M$ between smooth projective
geometrically integral varieties whose generic image lies in
the regular domain of $a$, and whenever the generic image of
$a$ lies in the regular domain of $f$, respectively, one has
\[
 \gamma_{a\circ b}=(b^*\otimes1)\gamma_a,\qquad
 \gamma_{f\circ a}=(1\otimes u^\vee)\gamma_a .
\]
These formulas for $\gamma$ are understood when the evaluation
$a$ is isotropic; the corresponding identities for $\eta$ hold
without the isotropy hypothesis. In the first formula $b$ need
not be dominant. For a smooth projective variety mapping to the graph resolution,
the graph identity holds even over the indeterminacy locus; it
also holds for the first components if both images are isotropic.
All constructions commute with field extension.
\end{proposition}
\begin{proof}
By polarized Fujiki, $T_\ell$ is the orthogonal complement of
the divisor classes for $\int xyh^{2n-2}$, with $h$ ample over $k$
(first impose orthogonality to $h$). Thus the inclusion tensor is Galois invariant. Restriction to a
closed point and corestriction give injectivity of base cohomology,
so no Hochschild--Serre differential enters the bottom row.
Geometric $H^1$ vanishes on $Y$ and its blowup graph; the tensor
therefore survives $d_2,d_3$ and lifts uniquely modulo base classes. The graph identity follows from
Lemma~\ref{lem:similitude}.

Resolve $a$ by smooth blowups. The extra summands in degree two,
$H^0(C,W(-1))$ for the centers $C$, inject into their geometric
counterparts. The exceptional components of the pullback tensor vanish since
they are of type $(1,1)$ and $T$ is simple. Hence the lift descends uniquely
modulo base classes; a common resolution gives independence of choices.

If $a$ is isotropic, its pullback kills $\sigma$, hence $T$.
The quotient of geometrically trivial classes is
\[
 F^1/F^2=E_\infty^{1,1}
 =H^1(k,H^1(M_{\bar k},\Q_\ell)\otimes W).
\]
There is no incoming differential, and the outgoing one lands
in the injective bottom row. Resolutions chosen to be isomorphisms
on the regular domains allow even nondominant compositions to lift
rationally. Functoriality and the graph identity give the formulas
(with $u^r$ for iterates) and compatibility with field extensions.
\end{proof}

\begin{lemma}[Relative first component and horizontality]\label{lem:horizontalform}
Let $p:M\to B$ be smooth projective with geometrically connected
fibers between smooth geometrically integral varieties over $k$,
and let $a:M\ra Y$ be a rational evaluation isotropic on general
fibers. After shrinking $B$, there is a canonical class
\[
 \xi_a\in H^1(B,R^1p_*\Q_\ell\otimes W).
\]
Its restriction to the generic or any closed point of the retained
open is the first component of the fiberwise rational evaluation.
The class commutes with smooth base change between such bases,
restriction to smaller opens and base change to a point of the open,
where the fiberwise evaluation is generically defined.
Its restriction to $B_{\bar k}$ vanishes if and only if
$a^*\sigma$ annihilates every vertical tangent vector of $p$
on a dense open.
\end{lemma}
\begin{proof}
Shrink $B$ so that every fiber meets the regular domain densely.
Choose smooth projective compactifications and resolve the map
$\bar p:\overline M\to\overline B$ outside $M$. By isotropy and
simplicity, the canonical class of Proposition~\ref{prop:cov} restricts
to $F^1$ of the Leray filtration on $M$. Its first graded piece
lies in $H^1(B,R^1p_*\Q_\ell\otimes W)$, since there is no incoming
differential, while base classes lie in $F^2$. Common resolutions,
naturality and proper smooth base change give independence and
compatibility with the indicated base changes.

Over $\C$, the geometric relative class vanishes precisely when
\[
 t(T)\subset p^*H^2(B,\Q),\qquad
 t:T\to H^2(M,\Q).
 \tag{*}
\]
Indeed, $F^2$ is the image of the bottom-row edge map. By strictness
for mixed Hodge structures the weight-two image lifts through
$W_2H^2(B)=\operatorname{im}H^2(\overline B)$, with its $(2,0)$ part
lifting to $H^{2,0}(\overline B)$. The boundary Gysin sequence gives
injectivity of $H^{2,0}(\overline M)\to H^2(M,\C)$, since the kernel
of restriction is divisorial. Thus $\omega=a^*\sigma$ is pulled back
from $\overline B$.

Conversely, suppose $\omega$ is horizontal and express it in wedges
of base differentials. Closedness makes the coefficients constant
under relative derivations; geometric integrality of the generic
fiber puts them in the base field. To check regularity on
$\overline B$, write the rational two-form at a prime divisor as
\[
 dt\wedge\sum a_i dx_i+\sum b_{ij}dx_i\wedge dx_j
\]
using a uniformizer and separating residue coordinates. At a divisor above
it write $t=vs^e$ with $v$ a unit; $ds,dx_i$ extend to a differential basis.
A pole of order $h\ge1$ in an $a_i$ gives a pole of order $eh-e+1>0$
in the $ds\wedge dx_i$ coefficient, since
$d(vs^e)=evs^{e-1}ds+s^e dv$. Once the $a_i$ are regular, any pole in
a $b_{ij}$ persists. Both contradict regularity of the pullback.
Thus the Hodge morphism
$T\to H^2(\overline M)/\bar p^*H^2(\overline B)$ kills $\sigma$.
Simplicity gives (*), as required.
\end{proof}

\subsection{Albanese support}\label{sec:arith}

Let $\gamma\in H^1(k,H^1(M_{\bar k},\Q_\ell)\otimes W)$ be a first class on a smooth
projective geometrically integral $M$. The Albanese torsor gives
$H^1(M_{\bar k})\cong H^1(A_{\bar k})$, where $A=\Alb(M)$.
After finite extension, choose an Albanese map
and put $\End^0(A)=\End(A_{\bar k})\otimes\Q$.
By contravariance and Poincar\'e reducibility,
\[
 I_\gamma=\{v\in\End^0(A):v^*\gamma=0\}=e\End^0(A)
\]
for an idempotent $e$. Put $K=\operatorname{im}e$ in the isogeny category. Since $e$ acts
identically on $K$, the ideal consists of endomorphisms factoring
through $K$. Thus $K$ is intrinsic. The decomposition by $e,1-e$
writes $\gamma$ as the pullback of a unique class on $Q=A/K$ with
zero annihilator. We call $M\to Q$ the support map (up to translation)
and its image dimension the support dimension. For an abelian
variety, full support means $K=0$. Translation invariance of $H^1$
and transfer give independence of choices and finite extensions.

\begin{lemma}[Functoriality of support]\label{lem:support}
For any rational map $b:N\ra M$ of smooth projective
geometrically integral varieties, the pullback of $\gamma$
is zero if and only if the composite support map on $N$
is constant. The support quotient for the pullback is
isogenous to the image of $\Alb(N)\to Q$, compatibly with
the support maps. If $b$ is dominant, the two support
dimensions agree. An invertible Galois-equivariant
endomorphism of $W$ leaves support unchanged.
\end{lemma}
\begin{proof}
Let $h:A'\to A$ have image $J$. As $A'\to J$ splits up to isogeny,
$h^*\gamma=0$ if and only if $\gamma|_J=0$. Equivalently, the
idempotent projecting onto $J$ belongs to $I_\gamma$, or $J\subset K$.
Apply the criterion to $hv$ for all $v\in\End^0(A')$. The
annihilator of the pullback then corresponds to $\ker(A'\to Q)^0$,
so the support quotient is isogenous to the image in $Q$.
Define the Hom spaces after finite extension; transfer gives
independence of the extension. Rational maps to abelian varieties
extend, and the Albanese image generates the Albanese up to
translation, so the criterion for $b$ is constancy of the composite.
Dominance preserves the support dimension, and an invertible
coefficient operator preserves the annihilator.
\end{proof}

\begin{corollary}\label{cor:abelianmodel}
If a dominant isotropic parametrization $a:A\ra Z\subset Y$
from an abelian variety has full support, then $Z$ is
geometrically birational to an abelian variety isogenous to
$A$, and has full support on that model.
\end{corollary}
\begin{proof}
Choose a smooth model $M$ of $Z$. The map
$A\ra M\to\Alb(M)$ is an affine surjection, since its image generates
the Albanese. By covariance and Lemma~\ref{lem:support},
\[
 \dim A\le\dim Q_M\le\dim\Alb(M)\le\dim M\le\dim A.
\]
Equality throughout makes the composite an affine isogeny.
Geometrically, the function field of $M$ is intermediate in the
finite Galois extension given by this isogeny, with group acting
by translations. Thus $M$ is birational to a quotient of $A$ by a
finite subgroup, with full support by covariance and isogeny invariance.
\end{proof}

\begin{proposition}[Support and the vertical radical]\label{prop:fullsupport}
Let $p:\mathcal S\to B$ be a projective torsor under an
abelian scheme $\mathcal A/B$ of arbitrary relative dimension,
with $B$ smooth and geometrically integral. Let $a:\mathcal S\ra Y$
be isotropic on the general fibers. After a generically finite
base change and shrinking, the annihilating abelian subvariety
$K$ of the generic first class spreads to an abelian subscheme.
For the quotient $r:\mathcal S\to\mathcal S/K$ the form
$a^*\sigma$ is horizontal and descends to a regular two-form on
a smooth projective compactification of the quotient.
In particular, at the generic point,
\[
 \dim K\le\dim\bigl(T_{\mathcal S/B}\cap\ker(a^*\sigma)\bigr).
\]
Equivalently, the support quotient has dimension at least
the generic rank of the mixed pairing with the vertical tangent
space. If the vertical radical is zero, the generic first class
has full support, also after every finite extension of $k(B)$. This applies
in every dimension to a covering Lagrangian abelian family with
dominant generically finite evaluation.
\end{proposition}
\begin{proof}
After base change, spread out $K$ and put $B'=\mathcal S/K$.
The quotient is a torsor; $r$ is smooth projective with geometrically
integral fibers ($p$-ample implies $r$-ample). Its generic fiber is
a $K$-coset. After trivializing the torsors by finite extension,
the inclusion has homomorphism part $K\hookrightarrow\mathcal A$;
its first class vanishes by functoriality, covariance and transfer.
The generic Galois group surjects onto $\pi_1(B')$, so the relative
class vanishes. Lemma~\ref{lem:horizontalform} gives descent of the
form and puts the $r$-vertical tangent space in the $p$-vertical
radical. In the covering case the pulled-back form is generically
nondegenerate, giving full support even after finite extension.
\end{proof}

\subsection{Arithmetic specialization}

\paragraph{Finite-cover selection.}
Let $k$ be finitely generated of characteristic zero and
$T\subset\mathbb A^q_k$ nonempty open. By Hilbert irreducibility
\cite{FJ}, finitely many integral finite \'etale covers of $T$
simultaneously have integral fibers over some $t\in T(k)$.
If $k$ is dense in a finite extension $L/\Q_p$, one can impose any
nonempty local open in $T(L)$: Hilbert subsets of a Hilbertian valued
field are dense in the valuation topology
\cite[Lemma~4.1]{GeyerJarden}. The required fiber condition is integrality, not geometric
integrality. For finite \'etale surjections $A\to B\to\Spec k$,
integrality of $A$ implies that $B$ and the fiber of $A\to B$
over its unique point are integral. For a connected Galois cover,
an integral fiber is equivalent to surjectivity onto the finite
Galois group.

\paragraph{Selection on a tower.}
Let $c:C\to Y$ be smooth dominant between smooth geometrically
integral varieties over such $k$, with $k$ dense in $L$ as above.
Given finitely many integral finite \'etale covers of each
variety and a nonempty local open in $C(L)$, there is a closed
point $z$ on that open such that every cover of $C$ has integral
fiber over $k(z)$ and every cover of $Y$ has integral fiber
over $k(c(z))$. Here the local point specifies the embedding
of its residue field in $L$.

Put $d=\dim Y$, $s=\dim C-d$. Choose a generically
finite separable projection $\pi:Y\ra\mathbb A^d$ and
supplement $\pi c$ by $s$ relative coordinates to get
$\psi:C\ra\mathbb A^{d+s}$, generically finite separable.
After shrinking we obtain finite \'etale surjections $Y_T\to T\subset\mathbb A^d$
and $C_{T'}\to T'\subset T\times\mathbb A^s$, the latter
inside $c^{-1}(Y_T)$. The shrinkings meet the prescribed local open, since nonempty local
opens in a smooth variety are Zariski dense. By the inverse function theorem, $\psi$ has a
local branch there over a nonempty open of $T'(L)$. For the respective
covers $D_C\to C,D_Y\to Y$ form the finite towers
\[
\begin{split}
 &D_C|_{C_{T'}}\to C_{T'}\xrightarrow{\psi}T',\\
 &(D_Y|_{Y_T}\times\mathbb A^s)|_{T'}\to
     (Y_T\times\mathbb A^s)|_{T'}\to T'.
\end{split}\tag{H}
\]
The composites are integral finite \'etale covers of $T'$:
products with affine space and nonempty opens preserve integrality.
Choose a $k$-point in the domain of the local branch with integral
fibers in all composites, and lift it to $z$. The first tower
gives integrality over $k(z)$. In the second, the first $d$
coordinates are those of the projection of $c(z)$; the field-tower
observation gives integrality over $k(c(z))$, not necessarily over $k(z)$.

\begin{proposition}[Joint specialization]\label{prop:spec}
Let $B/k$ be smooth geometrically integral, with $k$ finitely
generated over $\Q$. Given finitely many continuous rational
$\ell$-adic representations of $\pi_1(B)$, for finitely
many primes $\ell$, there is a
Zariski-dense set of closed points whose joint image is the
whole joint image, after choosing compatible geometric
basepoints and paths (equivalently, up to conjugation).
For an abelian scheme $\mathcal A/B$ (or a torsor under it)
with a relative first class as in
Lemma~\ref{lem:horizontalform}, one can simultaneously
preserve the geometric rational endomorphism algebra, its
annihilator ideal for the first class, and the geometric
rational Hom spaces to and from any finite list of fixed
abelian varieties. In particular generic full support
specializes to full support at such points. A finite
extension of $k$ may be made to define the fixed varieties.
The endomorphism and first-class conditions can be imposed
for finitely many such families at once, using their joint
representation. These conclusions hold on any prescribed
nonempty open of $B$.
\end{proposition}
\begin{proof}
We use Serre's finite-quotient criterion
\cite[Section~10.6, p.~148]{SerreMW}. The joint image $\Gamma$ has an
open normal subgroup $P$ in the product of the pro-$\ell$ congruence
groups. Its Sylow subgroups are finitely generated, and $P$ is
pronilpotent, so $\Phi(P)$ is open and characteristic. A closed subgroup
surjecting onto $\Gamma/\Phi(P)$ intersects $P$ in a subgroup surjecting
onto $P/\Phi(P)$, and is therefore all of $\Gamma$. The connected
finite \'etale Galois cover associated with this quotient detects the
joint image. Apply finite-cover selection after a generically finite
separable projection to affine space.

Include in the joint representation $H=R^1p_*\Q_\ell$, the cohomologies
of the fixed abelian varieties, $W$, and the extension
$0\to H\otimes W\to\mathcal E\to\Q_\ell\to0$ representing the
first class. A torsor and its abelian scheme have the same $H^1$.
Since the generic Galois group surjects onto $\pi_1(B)$,
Tate--Faltings \cite[Chapter~VI, Section~3, Theorem~1]{FW}
identifies the geometric rational Hom spaces, tensored with $\Q_\ell$,
with the tensors fixed by some open arithmetic subgroup. More precisely,
for each Hom tensor representation $V$ of $\Gamma$ this space is
\[
 V^{\mathrm{fin}}=\bigcup_{H\subseteq\Gamma\;\mathrm{open}} V^H.
\]
It is unchanged on passing to an open subgroup, since intersections
of open subgroups are open. Equal joint images give
equal dimensions; spreading out rational bases after finite \'etale
base change and using faithful specialization identifies the Hom spaces.

Write $c(g)$ for the cocycle given by a splitting of the extension.
On an open subgroup defining $v$, its pushout vanishes precisely when
$(v^*\otimes1)c(g)=gz-z$ for some $z\in H\otimes W$ and every $g$ in
that subgroup. Equal arithmetic images preserve this criterion, and transfer makes
it independent of further finite extensions. Thus the annihilator ideals
agree. Equality of arithmetic images, not merely their Zariski closures,
is essential.
\end{proof}
\bigskip
\section{Dynamics of Lagrangian abelian families}\label{sec:dyn}
\bigskip
In this section, we prove Theorem~\ref{thm:universal} using full support to
control successive images and periodic returns. 

If every generic consecutive restriction has degree $\deg f$, inverse fibers of the
iterates give a rational quotient with birational base dynamics.
Otherwise, Hilbert irreducibility and $p$-adic interpolation give a
non-preperiodic member with full return degree on its stabilized
orbit components. In dimension four, a proper component is a
totally invariant non-uniruled divisor. Both cases give a nef
isotropic class on a birational model unless the orbit is dense.

\subsection{Propagation and periodic members}

\paragraph{Regular inverse images and full sheets.}
For a dominant generically finite rational map $F$ between
smooth projective integral varieties let $U_F^{\rm et}$ be its regular
\'etale locus (the entire regular domain $U_F$ in the
hyper-K\"ahler case). Write $d=\deg F$.
A separated \'etale morphism of generic degree $d$ to a normal
integral target has at most $d$ points in each geometric fiber:
over a strictly henselian local target the points give disjoint
open and closed sections, hence distinct generic sheets.
Thus an integral $V$ meeting $U_F^{\rm et}$ with image $V'$
and restriction degree $d$ satisfies
\[
 (F|_{U_F^{\rm et}})^{-1}(V')=V\cap U_F^{\rm et}
\]
as reduced closed sets. Every component of the \'etale inverse image
dominates $V'$ by flatness, and the degree bound leaves only
$V\cap U_F^{\rm et}$. We call this full inverse-image saturation.

More generally, suppose a self-map $F$ preserves integral $V$ and all
successive regular \'etale domains meet $V$ densely. Put
$e=\deg(F|_V)$, and bound the fibers of its normalization
$\nu:V^\nu\to V$ by $b_V$. Then
\[
 \#\{x\in V\cap U_{F^t}^{\rm et}:F^t(x)=y\}\le b_Ve^t
 \quad(y\in V).
 \tag{*}
\]
By dominance and dimension, $V\cap U_{F^t}^{\rm et}$ is a component
of the \'etale inverse image of $V$. Normalization commutes with
\'etale base change, so the normalized component is \'etale of
degree $e^t$ over $V^\nu$. Every counted point lifts to it;
apply the fiber bound over $\nu^{-1}(y)$.
Restriction degrees are thus monotone along invariant integral
inclusions $W\subset V$ with regular generic orbits. Over a general
point of $W$, (*) gives $e_W^t\le b_Ve^t$, where
$e_W=\deg(F|_W)$. Taking $t$th roots and letting $t\to\infty$
gives $e_W\le e$. Hence full ambient degree on $W$ gives full
degree on $V$. By saturation, full degree at each step of a cycle
pulls containment of later members back along the regular generic orbit.

\begin{proposition}[Indeterminacy and propagation]\label{prop:prop}
Let $Z\subset Y$ be isotropic of dimension $a$ and support
dimension $s$. On a graph resolution $(p,q')$, every component
$E$ of $p^{-1}(Z)$ dominating $Z$ has isotropic image $Z'=q'(E)$
of dimension $b\le n$ and support dimension $s$. Moreover
\[
        \dim (p,q')(E)\le a+b-s.
\]
Thus the image in the graph of a geometric generic fiber over
$Z$ has dimension at most $n-s$.
In particular if $s=a=n$, $f$ is defined at the generic point
of $Z$ and propagates maximal support dimension. If $Z$ has
a full-support abelian model, all its images then have
full-support abelian models isogenous to it.
\end{proposition}
\begin{proof}
Choose smooth models of $E,Z,Z'$ after finite extension.
The graph identity gives isotropy of $Z'$ and identifies the
pulled-back first classes up to an invertible coefficient operator.
By Lemma~\ref{lem:support}, the common support quotient on $E$ maps
isogenously to both support quotients; its image has dimension $s$
in each and in their product. Over this image the joint projection
has generic fiber of dimension at most $(a-s)+(b-s)$, giving
$\dim(p,q')(E)\le a+b-s$.

If $s=a=n$, the geometric generic graph fiber over $Z$ is
zero-dimensional. It is connected by proper birationality and normality of $Y$.
The graph projection is therefore finite, hence an isomorphism,
near the generic point of $Z$. Covariance preserves isotropy and
support under the regular \'etale map; Corollary~\ref{cor:abelianmodel}
gives the abelian model. Iteration proves the assertion.
\end{proof}

\begin{lemma}[Spectral rigidity on support]\label{lem:spectral}
For a full-support first class on an abelian variety,
if an affine isogeny $h$ satisfies
$(h^*\otimes1)\gamma=(1\otimes(u^\vee)^r)\gamma$,
then $\deg h=m^{r\dim A}$.
\end{lemma}
\begin{proof}
Write $h=t_b\circ\varphi$ with $\varphi$ an isogeny. Translations
act trivially on $H^1$, so the covariance identity holds with
$\varphi^*$ in place of $h^*$. Since the tensor actions commute,
$(P_r(\varphi)^*\otimes1)\gamma=0$, where $P_r$ is the minimal
polynomial of $u^r$. Full support gives
$P_r(\varphi)=0$ in $\operatorname{End}^0(A)$. Thus every eigenvalue of
$\varphi^*$ on $H^1(A,\Q)$ has modulus $m^{r/2}$, and
$\deg h=\deg\varphi=|\det(\varphi^*|_{H^1(A,\Q)})|=m^{r\dim A}$.
\end{proof}

\begin{proposition}[Periodic support and escape]\label{prop:return}
A periodic full-support Lagrangian abelian-model member
has return degree $D^r$ for a return $f^r$. If any
consecutive image restriction has degree less than $D$,
all the orbit members are distinct.
\end{proposition}
\begin{proof}
On the abelian model the return is an affine isogeny of degree
$D^r$, by covariance and Lemma~\ref{lem:spectral}. Since each step
has degree at most $D$, all have degree $D$. Any other predecessor
of a cycle member would supply additional regular inverse points
over a general point, away from the image of its intersection with
the periodic predecessor, contradicting the fiber bound.
\end{proof}

\subsection{Invariant divisors and rational quotients}

\paragraph{Isotropic prime divisors.}
A nonzero effective prime divisor $H$ with $q(H)=0$ pairs positively
with an ample class by Fujiki and nonnegatively with any distinct
prime. Hence $H$ is movable \cite[Propositions~4.2 and~4.4]{Boucksom}.
Its strict transform is nef on a smooth birational model
\cite[Theorem~1.2]{MatsushitaZhang}, and remains effective and
isotropic by identification in codimension one. The fibration
follows from \cite[Theorem~4.5]{Riess} for $K3^{[n]}$-type or
\cite[Theorem~1.2]{EngelMauri} in general, with descent as in
Section~\ref{sec:proj}.

\begin{proposition}[Totally invariant non-uniruled divisor]\label{prop:invariant}
In any even dimension, suppose $F=f^r$ with $r>0$
and $\deg F>1$ preserves a non-uniruled prime divisor $H$
and $\deg(F|_H)=\deg F$. Then $H$ is movable in the
closed-cone sense and $q(H)=0$, and its strict transform is a
nonzero effective nef isotropic divisor on a smooth
projective hyper-K\"ahler birational model. It determines a
rational Lagrangian fibration by the general semiampleness
theorem \cite{EngelMauri}, or, in $K3^{[n]}$-type, by the
known-type fibration theorem \cite[Theorem~4.5]{Riess}.
\end{proposition}
\begin{proof}
Full inverse-image saturation and \'etaleness give $F^*H=H$:
indeterminacy has codimension at least two. Pullback is therefore
an automorphism of each finite-dimensional space
$H^0(Y,\mathcal O(jH))$ of rational functions with these pole bounds. If $H$ were big, a birational
$|jH|$ would conjugate $F$ to a linear automorphism of its image,
contrary to $\deg F>1$. An effective divisor of positive square is big
\cite[Theorem~4.3(i)]{Boucksom}, whereas a prime divisor of negative
square is uniruled \cite[Theorem~4.5 and Proposition~4.7]{Boucksom}.
Thus $q(H)=0$, and the preceding argument applies.
\end{proof}

\begin{proposition}[Generic invariant correspondences]\label{prop:invariant-family}
Let $Y$ be a projective irreducible hyper-K\"ahler $2n$-fold
with a dominant rational self-map of degree $D>1$.
Suppose there is a dominant rational map to a base of dimension
strictly between $0$ and $2n$, with geometrically integral
generic fiber not of general type. Then the base dimension is at most $n$, and a smooth
projective hyper-K\"ahler birational model has a nonzero
effective nef isotropic class. If the base dimension is
$n$, the quotient becomes a regular Lagrangian fibration
on such a model, up to birational replacement of its base. In particular the nef alternative holds for a nonconstant
equivariant rational quotient with birational base return
under some $f^r$, $r>0$ (take rational Stein factorization).

More generally let $\mathcal V\subset B\times Y$ be a
closed reduced correspondence, all components dominating
$B$, with $B$ integral of finite type, projection to $Y$ dominant,
and generic fiber strictly smaller than $Y$. If the correspondence is
preserved fiberwise by $f^r$ on its regular domain, then
the preceding conclusion holds. In particular a proper
stabilized orbit closure of the geometric generic member
of a covering Lagrangian abelian family gives this nef
isotropic alternative, in any dimension.
\end{proposition}
\begin{proof}
Suppose first that $hF=gh$ with $g$ birational and $h$ nonconstant.
The induced subfield $K_0$ is preserved by $F^*$, as is its finite
relative algebraic closure $K_1\subset k(Y)$: indeed
$F^*K_1\subset K_1$ and the degrees over $K_0$ agree.
The base return remains birational after rational Stein factorization,
and its base has dimension less than $2n$, since $\deg F>1$.
By multiplicativity the geometric generic fiber has return degree
$\deg F$. Source and target fibers have equal canonical volumes
by birationality on the base. If of general type, the canonical
formula on resolutions would give a strict volume inequality.

For any quotient with general fiber not of general type, pull back
an ample system on the base to obtain a movable divisor $L$.
The proof of \cite[Proposition~3.1(1)]{AC} uses only that the
general fiber is not of general type and gives $q(L)=0$.
By \cite[Theorem~1.2]{MatsushitaZhang}, the nonzero effective
divisor $L$ becomes nef on a smooth projective birational model.
Fujiki gives numerical dimension $n$, whence
$\dim B\le\kappa(L)\le n$. When $\dim B=n$ we have
$\kappa(L)=n$, and $L$ defines a Lagrangian fibration
\cite[Theorem~1.2]{EngelMauri}. The original base field
is a subfield of the Iitaka field; relative algebraic closedness
and equality of transcendence degrees identify them.

For the correspondence, take the reduced closure in
$\overline B\times Y$ for a projective compactification $\overline B$.
The parameter fibers $C_x$ form a flat, geometrically reduced family
over a dense open of $Y$. Invariance extends over the regular
domain of $F$, giving $C_x\subset C_{F(x)}$; the Hilbert polynomials
give equality for general $x$.
The Hilbert-point quotient is nonconstant: otherwise the
correspondence would be a product there, contradicting properness
of the generic fiber over $B$ and dominance of each component over
$B$. Apply the quotient case. If the geometric generic orbit
closure is proper, its stabilized tail descends by degreewise
polynomial vanishing, is invariant by propagation and covers $Y$
by dominance of a fixed iterate family, giving the correspondence.
\end{proof}

\paragraph{The maximal birational quotient.}
Over algebraically closed $k$ let $K=k(Y)$,
$K_i=(f^i)^*K$, $K_\infty=\bigcap K_i$.
Every subfield is finitely generated over $k$, by taking the
relative algebraic closure of the field generated by a transcendence basis.
Since $f^*K_\infty=K_\infty$, it defines the maximal quotient
$h:Y\ra B_\infty$ with birational return. Its finite relative algebraic closure
$L$ in $K$ satisfies $f^*L\subset L$ with equal
degree over $K_\infty$, so $f^*L=L$ and
$L\subset\bigcap K_i=K_\infty$. Thus the geometric
generic fiber is integral. A nontrivial quotient
has intermediate dimension for $D>1$ and gives
the nef alternative by Proposition~\ref{prop:invariant-family}.

For the geometric generic point $x$ the inverse
classes $R_i(x)$ of $f^i$ over $f^i(x)$ are nested,
defined over $K_i$, and contained in the fiber
of $h$ through $x$. Their vanishing subspaces
in each very ample degree stabilize and descend
to every $K_i$, hence to $K_\infty$ by Pl\"ucker
coordinates. Since they vanish at the generic
point $x$, they vanish on that entire fiber.
Thus the closure of the union is the geometric generic fiber of $h$.

\begin{proposition}[Degree saturation]\label{prop:saturation}
Let a finite-type family of geometrically integral
subvarieties of dimension strictly between $0$ and $2n$
cover a projective
irreducible hyper-K\"ahler $2n$-fold $Y$, with a dominant
rational self-map of degree $D>1$. Suppose that for each
positive $r$ the generic restriction of $f^r$ has degree
$D^r$, and the generic successive images lie in the
regular domains. Then a smooth projective birational
hyper-K\"ahler model has a nonzero effective nef isotropic
class.

If in addition the member dimension is $a\le n$ and the
incidence evaluation is generically finite, then $a=n$,
exactly one distinct member passes through a general
point, and the family defines an invariant rational
Lagrangian fibration with birational base return,
regular on a smooth hyper-K\"ahler birational model.
\end{proposition}
\begin{proof}
A generic incidence point maps to the generic point of $Y$.
By saturation every inverse class lies in $V_b$ over the geometric
incidence field. Their union is dense in the fiber of
$h:Y\ra B_\infty$ over that field. Since $V_b$ is proper, the
quotient is nonconstant and Proposition~\ref{prop:invariant-family}
gives the nef alternative. Under the additional hypotheses, its
fiber dimension satisfies $n\le d\le a\le n$, by the same
proposition. Consequently $d=a=n$, the generic member equals the
fiber, and it is uniquely determined by $h$. The quotient is regular
on a Lagrangian birational model.
\end{proof}

\subsection{Arithmetic selection of full-degree orbits}

\begin{proposition}[Full-degree arithmetic selection]\label{prop:full-degree-selection}
Let $k$ be finitely generated of characteristic zero,
$Y$ smooth projective geometrically integral, and $f$
a dominant rational self-map of degree $D>1$.
Let $C\to Y$ be smooth dominant
with $C$ smooth geometrically integral (one may shrink
$C$). After finite extension of $k$, one can choose
a closed point $z$ of $C$ in any prescribed nonempty
open, satisfying the joint-image conditions of
Proposition~\ref{prop:spec} for finitely many representations
on $C$, such that $x$ is its image in $Y$ and:
\begin{enumerate}
\item every forward orbit point is in the regular
\'etale locus of $f$;
\item for some $r>0$, the geometric closure $W$ of
$\{f^{ri}(x):i\ge0\}$ is integral, and every infinite
subsequence has the same closure;
\item $\deg(f^r|_W)=D^r$.
\end{enumerate}
If an integral subvariety containing $W$ is preserved
by some $F=f^{ar}$, its return degree is $\deg F$.
\end{proposition}
\begin{proof}
Write $c:C\to Y$ and shrink $C$ to the prescribed open, whose
fundamental group still surjects onto the original one.
We take joint images after the finite constant extensions below.

\emph{A common return disk.}
Spread out $Y,f$ over a finitely generated integral ring, localizing for smooth good
reduction and a nonempty regular \'etale locus. By
\cite[Theorem~1]{Cassels} embed the ring in $\Z_p$, for a prime $p>2$,
with the required denominators units. The finite-field periodic point
theorem \cite[Corollary~2]{AmerikNonpreper} gives a cycle avoiding
indeterminacy and ramification. After a finite unramified extension
$L/\Q_p$ the cycle is residue-rational. The return-disk construction
\cite[Propositions~3--4]{AmerikNonpreper} applies to this model:
in the $p$-scaled \'etale coordinates the return has integral Tate
series, affine reduction with invertible linear part, and higher-degree
coefficients divisible by $p$. Thus for some $r>0$, $g=f^r$ is congruent
to the identity modulo $p$ in the Tate algebra. Every intermediate
iterate stays in the regular \'etale cycle disks. Poonen's interpolation
theorem \cite[Theorem~1]{Poonen}, since $1>1/(p-1)$, gives
\[
 \Phi_x:\Z_p\to\mathcal D,\qquad
 \Phi_x(j)=g^j(x)\quad(j\ge0)
\]
on the return disk $\mathcal D$. Only the model over the valuation ring is needed, not the
number-field hypothesis. The same disks and series retain the
congruence under finite local extensions.

After each extension, adjoin an algebraic number generating it
(Krasner's lemma) to make the ground field dense. In \'etale
coordinates, approximation and quasi-finiteness give dense
algebraic points. Nonempty local opens are Zariski dense.

\emph{Selection at the two residue fields.}
On a nonempty target open $Y_g$, the full regular inverse
cover $Z_g\to Y_g$ of $g$ is integral finite \'etale of
degree $D^r$, with all successive inverse steps regular
\'etale. As $c$ is smooth and dominant, the return disk meets $Y_g\cap c(C)$
in an algebraic point with an algebraic lift to $C$. After finite
local and ground field extensions, choose a local neighborhood of
the lift mapping into the disk over $Y_g$ and make the ground field
dense as above. Over this field take the connected finite \'etale
detecting cover of $c^{-1}(Y_g)$ from Proposition~\ref{prop:spec};
the fundamental group of this open surjects onto that of $C$.
Apply (H) to the detecting cover and $Z_g\to Y_g$ on the retained
local open. This gives $z$ with full joint image and $x=c(z)$
in the disk, with $G_{k(x)}$ transitive on the $D^r$ inverse sheets.
The inverse fiber is integral over $k(x)$, not necessarily
$k(z)$. The disk gives (1).

\emph{Full degree from interpolation.}
Let $W$ be the reduced geometric orbit closure for $g$.
Pull back a polynomial vanishing on an infinite subsequence
of the orbit by $\Phi_x$. After a finite local extension for
its coefficients, the resulting restricted analytic function
has infinitely many zeros and hence is zero. Every infinite
subsequence therefore has closure $W$, and so the component of
$W$ containing such a subsequence is the whole of $W$.
The homogeneous ideal is Galois invariant over $k(x)$, so $W$
descends there. This proves (2).

The same identity principle gives $\Phi_x(-1)\in W$ and
$g\Phi_x(-1)=x$, since $g\Phi_x(j)=\Phi_x(j+1)$ identically.
Finiteness of the inverse fiber makes this predecessor algebraic;
Galois transitivity puts every inverse sheet in $W$. The dense
tail makes $g|_W$ dominant. Moreover $x$ is smooth on $W$:
tangent dimensions cannot decrease under the ambient \'etale
return, so otherwise its dense orbit would lie in the singular
locus. Over the smooth locus of $W$, the restriction is a
component of the ambient \'etale inverse image by dominance and
dimension. All $D^r$ inverse points lie in this restriction
over $x$, so the fiber bound gives $\deg(g|_W)=D^r$, proving (3).
For $V\supset W$ preserved by $F=f^{ar}$ the successive
regular \'etale domains meet $V$ densely because they
contain the orbit on $W$. Apply (*) and monotonicity of
restriction degrees to $W\subset V$.
\end{proof}

\subsection{Coisotropic orbit closures and full-degree reduction}\label{sec:divisors}

Let $Z_i=f^i(Z)$ be distinct full-support Lagrangian abelian-model
$n$-folds. The tail closures stabilize. Each component contains
a dense union of members, has dimension greater than $n$ and
meets the regular domain by Proposition~\ref{prop:prop}. The
closures of the images give the same union, so $f$ permutes its
components. The permutation is transitive: the cycle of any tail member
contains its successors. No tail member lies in two components,
since its successors would lie in a proper union of cyclic
intersections. Hence for each return $F=f^r$ the corresponding
residue subsequence is dense in its component. Define the
components and their models after finite extension.

Full return degree on a proper cycle gives full degree at
every step. Full inverse-image saturation pulls containment
in the cyclic union back to the initial member. 

Write $\dim V=n+j$, $c=n-j$, $1\le j<n$, and let $\omega$
be the pulled-back form on a smooth projective model $M$.
At a general smooth point of an orbit member its Lagrangian
tangent $L$ satisfies $T_V^\perp\subset L\subset T_V$.
Density gives coisotropy of $V$, with $\rank\omega=2j$.
The radical $\mathcal F$ has rank $c$, is integrable by
closedness, and is tangent to the orbit members.
The return satisfies $F^*\omega=\lambda^r\omega$.

As in the non-uniruledness argument of \cite[Section~3.2]{AV},
$M$ cannot be uniruled. Indeed, if $\Pj^1\times S\ra M$ is a
generically finite uniruled parametrization, the K\"unneth formula
puts its rational-fiber direction in the radical of the pulled-back
form. Choose a member meeting the \'etale image of the parametrization and
its own abelian-model open. A component of its inverse image dominating
the member is tangent to the rational direction, so its projection to
$S$ has positive-dimensional general fibers and it contains a general
rational fiber. Its nonconstant image meets the abelian-model open, impossible.

\begin{corollary}[Full-degree reduction for abelian families]\label{cor:full-degree-reduction}
In the covering Lagrangian abelian-family setting,
either the nef isotropic alternative holds, or
one can choose a closed full-support member whose
orbit is dense or whose stabilized proper tail
components all have full return degree and dimension
strictly greater than $n$. The selection can also
impose any finite list of joint-image conditions on
the family. The geometric conclusions hold over every
characteristic-zero field after finite extension by descent;
full support is asserted over the finitely generated
field used in the argument.
\end{corollary}
\begin{proof}
If every generic consecutive restriction has degree $D$, apply
Proposition~\ref{prop:saturation}. Otherwise fix a step of
generic degree $d<D$ and take the relative image closures of
the finitely many iterates up to that step in $B\times Y$.
After shrinking $B$, their fibers are geometrically integral
and equal the fiberwise image closures: the evaluation images
contain dense opens, with complements of smaller relative
dimension. At the chosen step the regular source is finite
\'etale of degree $d$ over a dense target open. Shrink $B$
again so that these loci are dense in every fiber. Each fiber
then has restriction degree $d$.

Apply Proposition~\ref{prop:full-degree-selection} on the regular
\'etale evaluation locus $C$ of $\mathcal S$, including the
pullbacks of the family representations. The generic torsor
is geometrically integral, so $C\to B$ realizes the full image
after the indicated constant extension. The selected member has
full support and retains the strict inequality; its iterates are
distinct by Proposition~\ref{prop:return}. The infinite-subsequence
property puts $W$ in a stabilized tail component. Apply the last
assertion of Proposition~\ref{prop:full-degree-selection} to a
common multiple of its period and $r$: the component, hence the
cycle, has full return degree. Every component has dimension
greater than $n$. Descent gives the geometric conclusions over
any characteristic-zero field.
\end{proof}

\subsection{Proof of the main theorem}

\begin{proof}[Proof of Theorem~\ref{thm:universal}]
By Corollary~\ref{cor:full-degree-reduction}, either there is a
nef isotropic class or a full-support member with dense orbit
or proper periodic orbit components of full return degree and
dimension greater than two. In dimension four, these proper
components are non-uniruled divisors. Proposition~\ref{prop:invariant}
again gives a nef isotropic divisor on a birational model.

In both nef cases, the divisor defines a Lagrangian fibration by
\cite[Theorem~1.2]{EngelMauri} (or \cite[Theorem~4.5]{Riess}
for $K3^{[2]}$-type), which descends with its model as in
Section~\ref{sec:proj}. If $b_2(Y)\ge5$, Gong
\cite[Theorem~4.7 and Remark~4.8]{Gong} gives potential density.
If the orbit is dense, the initial abelian model has dense rational
points after a finite extension \cite[Theorem~3.10]{LaiNakahara},
and their images are dense in every successive member.
\end{proof}
\bigskip
\section{Hessian loci and singular direction curves}\label{sec:mechanisms}\label{sec:hessian}
\bigskip
In this section, we prove Theorem~\ref{thm:boundary}, by finding a tangent section
whose direction curve is the union of two integral plane cubics,
at least one singular. 

Nesterov and Oberdieck
\cite[Lemma~3.1 and Remark~3.4]{NO} show that the rank-at-most-four
Hessian locus is nonempty and connected; for a general cubic it
is a smooth curve, with discriminant degree $3780$ on the
ordered-factor cover \cite[Corollary~3.3 and Lemmas~3.7--3.9]{NO}.
For any fixed plane-free cubic we bound the degree of a complete
curve of generic Hessian rank four. On its ordered-factor cover,
the discriminant degree exceeds the contribution at coincident
factors. This gives the required point of rank four and bounds
the degree of the field extension.

\subsection{Rank loci of families of symmetric forms}

\begin{lemma}[Rank loci, kernel bundles and degeneration of factors]\label{lem:quadric-transversality}\label{lem:nodaldisc}\label{lem:kerneldeterminant}\label{lem:schur-arc}
Let $q:E\to E^\vee\otimes A$ be a symmetric form on a
vector bundle $E$ of rank $r$ with value line $A$,
over a characteristic-zero base. Let $I_j(q)$ be the ideal
of its $j$-minors, defined using local trivializations.
\begin{enumerate}
\item On a smooth base, at a rank-$s$ point with kernel
$K$, the scheme of rank at most $s$ is locally cut out
by the entries of the Schur matrix, whose differential
is $T_bB\to\operatorname{Sym}^2 K^\vee\otimes A_b$.
Assume the quadratic equation is not identically zero
on the local base component, so the relative quadric is
a hypersurface in the projective bundle. It is smooth
at every geometric point of the projective kernel
exactly when the image linear system of this differential
is basepoint-free there.
In that case the dimension of the image is at least
$\dim K$, and the rank-$s$ stratum has local embedding
dimension at most $\dim B-\dim K$. On a smooth surface
base, if the total space of the relative quadric is smooth
and all forms are nonzero, the discriminant (if nonempty)
is a reduced curve, smooth at corank one and with an
ordinary node at every corank-two point; larger corank
cannot occur.
\item On a normal integral base with generic rank $s>0$,
let $K=\ker(q)$ be the saturated kernel sheaf and let
$E_{I_s}$ denote the effective Weil divisor given by the
codimension-one valuations of the nonzero ideal $I_s(q)$.
Then in the divisor class group, using reflexive
determinants,
\[
 [E_{I_s}]=s[A]-2[\det E]+2[\det K].
\]
On a smooth complete curve with trivial $E$, its degree
is $s\deg A-2\deg\det K^\vee$. If the form has constant
rank $s$ everywhere, the kernel and quotient are vector
bundles and there is a line-bundle isomorphism
\[
           (\det K^\vee)^2\cong
           A^s\otimes(\det E^\vee)^2.
\]
\item Along a nonconstant complex analytic arc whose
punctured generic rank is $s+1$ and special rank is $s$,
the Schur matrix has rank one over the fraction field.
After at most quadratic ramification it is $M=-u^2$
for a holomorphic covector $u$ vanishing at the special
point (here $u^2$ is the symmetric square matrix
$(u_i u_j)$). With all orders measured in the new
uniformizer, $\ord I_{s+1}(q)=2\ord u$, where the order
of a matrix or a vector means the least order of its
entries. If in local coordinates $v$ at the special
point $M=\Theta(v)+O(v^2)$ with $\Theta$ injective
and $v(0)=0$, then $\ord v=2e$ and
$M-\Theta(v)=O(\tau^{4e})$ for $e=\ord u$.
For ordered rank-two factors specializing to $q_0=t^2$,
writing $q=A_qt^2+2t\ell+q_K$ gives the factors
$t=-\ell/A_q\pm u/\sqrt{A_q}$ without additional
ramification.
\end{enumerate}
\end{lemma}
\begin{proof}
Choose an invertible rank-$s$ block $P$ complementary to the
kernel. Schur elimination gives
\[
 q=\begin{pmatrix}P&C\\C^{\mathsf t}&Q\end{pmatrix}
 \sim\operatorname{diag}(P,M),\qquad M=Q-C^{\mathsf t}P^{-1}C.
\]
Thus $I_{s+1}(q)=I_1(M)$ and $dM=dq|_K$, since $C=Q=0$ at the point.
Along $\Pj(K)$ the vertical derivatives vanish; smoothness is
therefore equivalent to basepoint-freeness of the base derivatives.
The dimension theorem requires at least $\dim K$ independent
quadrics, giving the tangent bound. Over a surface the differential
is nonzero at corank one and gives a basepoint-free binary pencil
at corank two. This pencil meets the conic of squares transversely:
the tangent at $l^2$ consists of quadrics divisible by $l$.
Thus the determinant has distinct linear initial factors and an
ordinary node at corank two. In particular it cannot vanish identically.

For (2), the saturated kernel splits off over each codimension-one
discrete valuation ring; the determinant on $E/K$ generates
$I_s(q)$. It is a section of $A^s\otimes(\det(E/K)^\vee)^2$.
Reflexive determinants give the class formula without assuming
that the ideal is invertible. Taking degrees gives the curve
formula; in constant rank the determinant is nowhere zero.

For (3), rank one gives $M_{ij}^2=M_{ii}M_{jj}$. Choose a least-order
diagonal entry, and after at most quadratic ramification put
$u_i=\sqrt{-M_{ii}}$, $u_j=-M_{ij}/u_i$. These are holomorphic,
$M=-u^2$, and $\ord I_{s+1}=2\ord u$. Injectivity of $\Theta$
gives $\ord v=2e$ and the quadratic error. For ordered factors
$q=A_q(t+l_1)(t+l_2)$ we have $\ell/A_q=(l_1+l_2)/2$ and
$M=-A_q(l_1-l_2)^2/4$. Since the unit $A_q$ has a holomorphic
square root, no further ramification is required.
\end{proof}

\subsection{Rank estimates for the Hessian}

Bricalli, Favale and Pirola \cite[Proposition~2.5(b)]{BFP}
bound the dimensions of the ambient Hessian rank loci of a smooth
cubic. We bound their intersections with the cubic using the
polar system on the Hessian kernel.
\begin{lemma}[Polar transversality and kernel rank]\label{lem:nosq}\label{lem:gauss-transversality}\label{prop:constant-rank-kernel}
Work geometrically in characteristic zero, write $V$ for
the ambient vector space of dimension $N$, and polarize the
homogeneous cubic as $F_X(v)=T(v,v,v)$. Harmless nonzero
scalar factors in its Hessian do not change the rank loci
or minor ideals. At a Hessian rank-$s$ point the residual
differential (after trivializing the value line) is
\[
 \Theta:T_pX\to\operatorname{Sym}^2K_p^\vee,\quad
 v\mapsto T(v,-,-)|_{K_p}.
\]
It is basepoint-free on $\Pj(K_p)$. For $c_0=N-s>0$, let $d_0$ be the polar-system dimension of $g=F_X|_{K_p}$. The local embedding dimension of $X\cap D_s$ is at most
\[
 N-2-\max\{c_0,d_0+1+\dim\operatorname{Sing}(g)\},
\]
where $\operatorname{Sing}(g)$ is the common zero scheme of the polars (dimension $-1$ if empty). In particular the bound is $s-2$, improving to $s-3$ if the kernel polars are independent and $g$ is singular. If $s\ge3$, $c_0\ge2$ and $s$ is a global lower bound with independent kernel polars at all rank-$s$ points, then $\dim(X\cap D_s)\le s-3$. Moreover at a general point of any generically reduced component of $X\cap\Pj(W)$, $K_p\cap W=0$.
\end{lemma}
\begin{proof}
The vector tangent hyperplane is the annihilator of $T(p,p,-)$;
it contains $K_p$, whereas $p\notin K_p$. Schur elimination gives
the displayed differential, which descends modulo $p$ because
$T(p,K_p,-)=0$. The tangent dimension is $N-2-\rank\Theta$.
A basepoint $a\in\Pj(K_p)$ would satisfy
$T(a,a,-)=\lambda T(p,p,-)$; then $a+cp$, with $c^2=-\lambda$,
would be a nonzero singular vector of $F_X$, since $T(a,p,-)=0$.
Thus $\Theta$ has basepoint-free image of dimension at least $c_0$.
It contains the $d_0$-dimensional kernel-polar system. If the common
zero scheme of that system has dimension $j\ge0$, at least $j+1$
additional independent quadrics are needed to cut it out completely.
If it is empty, $\rank\Theta\ge d_0$ suffices. This proves the
local estimate.

Under constant rank, $(\det K^\vee)^2\cong A^s$ for
$A=\mathcal O_X(1)$. The kernel-cubic discriminant has determinant
character $3\cdot2^{c_0-1}$ and is a section of $A^{3s2^{c_0-2}}$.
Positivity forces a singular kernel cubic on every positive-dimensional
complete component, even if the section vanishes identically.
The improved local bound there bounds the component dimension.

At a general point of a generically reduced component of
$X\cap\Pj(W)$, its tangent space equals that of the scheme-theoretic
intersection. Since $p\notin K_p$, vectors in $K_p\cap W$ give
projective tangent vectors injectively, killed by the Gauss
differential. The finite Gauss map is generically immersive on
the component in characteristic zero, so $K_p\cap W=0$.
\end{proof}

\paragraph{Rank-one exclusion.}
By the rank-one case of \cite[Theorem~3.4]{BFP}, a rank-one
Hessian point $a$ gives a cyclic splitting. Explicitly,
$T(a,-,-)\sim\ell^2$ with $\ell(a)\ne0$ by smoothness;
the splitting uses $V=\langle a\rangle\oplus\ker\ell$.
Let $X^\circ$ be the complement of the rank-one kernel hyperplanes.
For $p\in X^\circ$, $T(p,a,-)\sim\ell(p)\ell\ne0$, so $a\notin K_p$.

\begin{proposition}[Corank-two obstruction]\label{prop:polar-pair}\label{lem:rankfour-surfaces}\label{lem:disjoint-projections}
If $N\ge6$, $X$ contains no plane and $X\cap D_2=\varnothing$, every integral codimension-two subvariety of $X$ of generic Hessian corank two is contained in a rank-one kernel hyperplane.
\end{proposition}
\begin{proof}
At a general $p\in S$, $\Theta$ has rank two: it is basepoint-free
and $T_pS\subset\ker\Theta$. Its annihilator in $\operatorname{Sym}^2K_p$
is spanned by a product $ab$ of distinct projective kernel vectors,
since a square would give a basepoint. Order them after a finite
cover of the generic point and take the integral projective closure
of their graph over $S$. On this graph,
\begin{equation}\label{eq:universal-polar-pair}
 T(p,a,-)=T(p,b,-)=0,\qquad T(a,b,-)\wedge T(p,p,-)=0.
\end{equation}
Even at rank drops, basepoint-freeness excludes $a=b$.
The vectors $p,a,b$ are independent since $p\notin K_p$.
The identities eliminate all mixed terms, giving
\begin{equation}\label{eq:universal-polar-plane}
 F_X(up+va+wb)=v^3F_X(a)+w^3F_X(b).
\end{equation}
Plane-freeness implies that $F_X(a)$ and $F_X(b)$ have no common
zero on the closed joint image of $(a,b)$. If both projections are
nonconstant, both meet $X$ and neither section vanishes identically.
On the normalization of the joint image, their nonempty zero
divisors have disjoint supports and ample sum, the pullback of
$\mathcal O(3,3)$. Connectedness of ample divisors
\cite[Chapter~III, Corollary~7.9]{HartshorneAG}
forces this image to be a curve.

A general pair then has a family of centers of dimension at least
$N-5>0$. Finiteness of the Gauss map and
\eqref{eq:universal-polar-pair} imply $T(a,b,-)=0$.
Put $W=\ker H(a)\cap\ker H(b)$; smoothness gives
$W\cap\langle a,b\rangle=0$. A line in $X\cap\Pj(W)$, joined to
a zero of the binary cubic on $\langle a,b\rangle$, would span
a plane on $X$, as the mixed polars vanish. In particular
$X\cap\Pj(W)$ is a proper cubic section, and it contains the
center family. Thus $\dim W-2\ge N-5$.
Since $W+\langle b\rangle\subset\ker H(a)$, we get
$\rank H(a)\le2$. But $D_2$ is finite, being projective and
disjoint from $X$, a contradiction to nonconstancy of $a$.

We may therefore assume that $a$ is constant. The proper section
$X\cap\Pj(\ker H(a))$ contains $S$ of dimension $N-4$,
so $\rank H(a)\le2$. If equality holds, this section is
scheme-theoretically integral (a linear factor would give a plane
on $X$), and hence equals $S$. Its Gauss image has dimension
$N-4\ge2$, so is not contained in the line $\Pj(\operatorname{im}H(a))$.
By \eqref{eq:universal-polar-pair}, $T(a,b,-)=0$ at a general point.
Then $b\in K_p\cap\ker H(a)$, contradicting
Lemma~\ref{lem:gauss-transversality}. Rank zero is impossible by
smoothness; hence $a$ has rank one.
\end{proof}

The projective locus of symmetric $n\times n$ matrices of corank
at least two has codimension three and degree $\binom{n+1}{3}$
\cite[Proposition~12(b)]{HarrisTu}. Every component of a linear
section has at least the expected dimension. The reverse bound
gives a proper intersection, of determinantal degree with positive
integral multiplicities; its reduced degree is no larger.
A proper cubic section triples the cycle degree, as does finite
flat pullback of degree three with the pulled-back hyperplane
bundle, by the projection formula.

\subsection{A complete curve in the Hessian rank locus}
For the remainder of this section we work over $\C$ with $N=6$ and
$X$ plane-free. Write $Z_i=X\cap D_{6-i}$, with its reduced structure.
If $q_p=0$, the tangent section is a cone over a cubic surface.
That surface must be smooth, since otherwise the cone has a
positive-dimensional singular locus. A line on the cubic surface
then spans a plane with the vertex, contrary to our hypothesis.
Thus $X\cap D_2=\varnothing$.

On each plane factor of a rank-two direction quadric, or the
reduced plane of a rank-one quadric, the direction cubic is
geometrically integral: a zero form or linear factor would give
a line of directions spanning a plane on $X$ with $p$.
At Hessian rank three this is the kernel cubic, whose partials
are independent since it cannot be a binary cubic after a linear
change of coordinates. Lemma~\ref{prop:constant-rank-kernel}
with $s=3$ gives finiteness of $Z_3$.

\begin{lemma}[Complete Hessian curve]\label{lem:rankfourdim}
$D=\overline{Z_2\cap X^\circ}_{\rm red}$ is nonempty and pure one-dimensional, of degree at most $105$. Its rank-four points lie in $X^\circ$ and have local dimension one in $Z_2$. In the cyclic case $D$ has degree at most $60$.
\end{lemma}
\begin{proof}
By Lemma~\ref{lem:nosq}, the dimension at rank four is at most two;
Proposition~\ref{prop:polar-pair} excludes all two-dimensional
components meeting $X^\circ$. The rank-three locus is finite.

There is at most one rank-one axis. Indeed, the linear factors
of two distinct rank-one Hessians are independent, since the
Hessian linear system is injective (a vanishing polar gives
a singular vector). Their mixed polar, proportional to both,
vanishes. Splitting off the two cubes leaves a smooth cubic in
four variables. Joining a line on its cubic surface to a zero
of the binary form on the axes gives a plane on $X$.

Suppose first that there is no axis, so $X^\circ=X$.
The ambient $D_4$ is a linear section of the symmetric determinantal
locus, with every component of dimension at least two and meeting
$X$. Since $\dim Z_2\le1$, every ambient component has dimension
two and none lies in $X$. Thus the intersections are proper,
nonempty and pure one-dimensional, of generic rank four and
reduced degree at most $3\binom73=105$.

If there is an axis, write $F_X=w^3+G$ over the algebraic closure,
with $G$ smooth in five variables. Projection from the axis
(outside $X$) is a finite flat triple cover of $\Pj^4$, locally
$w^3=-G$, with pulled-back hyperplane bundle.
Let $C=(\rank H_G\le3)$. The block Hessian
$\operatorname{diag}(6w,H_G)$ identifies its inverse image with
$Z_2$ off the branch, and puts its intersection with the branch
in the finite rank-three locus of $X$. The dimension theorem makes $C$ nonempty with components of
dimension at least one. None lies in the branch cubic. Finite
flatness and the bound on $\dim(Z_2\cap X^\circ)$ give dimension
one for each component. Thus $C$ is a proper linear section of
reduced degree at most $\binom63$. Its reduced structure has finite
flat inverse image; going down at minimal primes implies that
every component dominates a curve component, none lying over a
branch point alone. The reduction is $D$, pure one-dimensional
of degree at most $3\binom63=60$. Its points on the branch have rank three.
Off the branch the local dimension at rank four is one, as required.
\end{proof}

At rank four, the direction curve is a reduced union of two
integral plane cubics (by unmixedness and generic reducedness).
At rank three, the factors coincide and the reduced curve is
the integral kernel cubic. The ordered cover lets us treat the
two discriminants separately.

\subsection{Discriminant divisors on finite covers}
\begin{theorem}[A zero of a section outside a prescribed locus]\label{thm:finite-cover-boundary}\label{lem:effective-cycle-selection}
Let $B$ be a normal projective scheme of pure dimension $n\ge1$ over a
characteristic-zero field, and let $f:Y\to B$ be finite, of generic
degree $e$ over each component of $B$. Suppose $Y$ is normal and each
of its components dominates a component of $B$. Let a group over $B$
permute transitively $r$ indexed line bundles with sections $(D_i,s_i)$,
whose product line bundle is $f^*D$. Let $Z\subset Y$ be an invariant
closed subset containing no component of $Y$. For a basepoint-free
ample line bundle $A$ on $B$, set
$N=c_1(D)c_1(A)^{n-1}[B]$ and $b=c_1(A)^n[B]$.

If a section is identically zero on a component, any designated section has a zero outside $Z$ over an extension of degree at most $eb$. Otherwise let $E$ be the part in $Z$ of $\operatorname{div}(\prod_i s_i)$. Then
\begin{equation}\label{eq:universal-excess}
 eN>\deg_{f^*A}E
\end{equation}
gives a zero of any designated section outside $Z$ of residue degree at most $(eN-\deg_{f^*A}E)/r$. For an ideal $I$ generically nonzero on all components, $E\le c E_I$ gives the sufficient excess $eN-c\deg_{f^*A}E_I>0$; a generically nonzero section of $I\otimes(f^*A)^j$ gives $N>cjb$.
\end{theorem}
\begin{proof}
If no section vanishes identically on a component, the product
divisor has degree $eN$ by the projection formula. Transitivity gives each
residual divisor degree $(eN-\deg E)/r$ after discarding components
in $Z$. Its intersection with $Z$ has dimension at most $n-2$.
Cut by $n-1$ general members of $|A|$ pulled back from $B$,
avoiding the image of that intersection. Positivity gives a nonzero
effective zero-cycle disjoint from $Z$.

If a section vanishes identically on a component, use the group
action to make it the designated section and cut the component
by $n$ members of $|A|$, avoiding $Z$. The degree is at most $eb$.
The cuts can be made over the infinite ground field, since
proper intersection and avoidance are nonempty open conditions.
A closed point of the resulting zero-cycle has residue degree
at most its degree. Finally $E\le cE_I$ bounds $\deg E$, while
a generically nonzero section of $I\otimes(f^*A)^j$ gives
$\deg E_I\le ejb$. Only the valuation cycle of $I$ enters the bound.
\end{proof}

\begin{proposition}[Discriminants of the two factors of a quadric]\label{prop:factor-discriminants}\label{thm:universal-boundary}\label{cor:numerical-mechanism}\label{prop:tangent-budget}
Let $R$ be a rank-$r$ bundle ($r\ge3$), $L\subset\operatorname{Sym}^2R^\vee$ a quadratic line subbundle of generic rank two on each component of $B$ as above, and $c_m$ a degree-$m$ form ($m\ge2$) valued in $M$, defined modulo multiples of $L$. Normalize the closure of the generic ordered factorizations to obtain $f:Y\to B$. The two restricted discriminants have product line $f^*D$, where
\[
 D=((\det R^\vee)^2 L^\vee)^{m(m-1)^{r-2}}
       \otimes M^{2(r-1)(m-1)^{r-2}}.
\]
At each codimension-one point of the normal ordered cover
on the collision locus, suppose
$\ord(\Delta_+\Delta_-)\le c\ord I_2(q)$, where $q$ locally
generates the pulled-back quadratic line and all valuations
are computed in the same upstairs discrete valuation ring. If neither discriminant is identically zero on any component
of the ordered cover, the residual degree of either is at least $N_0-c\deg_A E_{I_2(q)}$, with $N_0=c_1(D)c_1(A)^{\dim B-1}[B]$; positive excess selects a point of residue degree at most $N_0$. In the identically zero case the bound is $2b$, with $b=\deg_A B$.

In particular for a finite normal projective base $B\to X$ of positive pure dimension on which the Hessian has generic rank four on every component and nowhere rank two, put $N=\dim V\ge5$ and $A=\mathcal O_X(1)|_B$. Then
\[
 D\cong A^{9\cdot2^{N-4}},\qquad I_2(q)=I_4(H).
\]
The sufficient coarse excess is $4c<9\cdot2^{N-4}$; on a smooth complete curve of degree $d$ with neither discriminant identically zero the refined lower bound is
\[
 (9\cdot2^{N-4}-4c)d+2c\deg\det K^\vee
\]
for the saturated Hessian kernel $K$.
\end{proposition}
\begin{proof}
The multiplication map on pairs of projective linear forms is
proper and finite over nonzero factorizable quadrics. Normalizing
the reduced closure of the generic ordered factorizations gives
a finite double cover with involution, possibly disconnected. Its tautological factor lines satisfy
$L_+\otimes L_-\cong f^*L$; for their kernels,
$\det W_\pm^\vee\cong f^*\det R^\vee\otimes L_\pm^\vee$.
The restrictions of $c_m$ are well defined modulo $L$.
In $h=r-1$ variables the discriminant has coefficient degree
$h(m-1)^{h-1}$ and determinant character $m(m-1)^{h-1}$
\cite[Propositions~1.10 and~1.12(1)--(2)]{Stagliano}.
It thus takes values in
$(\det W_\pm^\vee)^{m(m-1)^{h-1}}
\otimes f^*M^{h(m-1)^{h-1}}$; multiplying gives $f^*D$.
On the collision locus the assumed order bound, ramification
indices and the projection formula for Weil divisors give
$\deg E\le2c\deg_A E_{I_2(q)}$, with no Cartier hypothesis.
Apply Theorem~\ref{thm:finite-cover-boundary} to the ordering involution.

For tangent sections, take $R=T_X(-1)$, $\det R\cong A^{-1}$ by
adjunction, $L\cong A^{-1}$ and $M\cong\mathcal O_B$. A change of splitting
of the tangent quotient changes the direction cubic only by a
multiple of the quadric. Substitution of $(r,m)=(N-2,3)$ gives
$D\cong A^{9\cdot2^{N-4}}$. The position vector has square zero and, with a transverse vector
of nonzero mixed Hessian pairing, gives an invertible two-by-two
block. Its orthogonal residual form is the direction quadric;
block elimination gives $I_4(H)=I_2(q)$. A general linear combination of the fourth minors,
sections of $A^4$, is generically nonzero on each component.
This gives the coarse bound. On a smooth curve the exact degree
is $4d-2\deg\det K^\vee$ by Lemma~\ref{lem:kerneldeterminant},
giving the refined bound.
\end{proof}

\subsection{Critical values and weighted rank equations}\label{sec:local-disc-mechanism}
\begin{lemma}[The rank condition after weighted rescaling]\label{lem:weighted-specialization}\label{lem:weighted-polar-rigidity}
Let $D_\beta=\operatorname{diag}(\beta^{w_i})$ for integral weights, $\ord\beta>0$, and $p=D_\beta P$ with regular $P$ on an arc. Suppose $F(p)=0$, $\rank H_F(p)\le r$ generically and $F_*$ is the weighted initial form of $F$. If $H_{F_*}(P(0))$ has an invertible principal $r\times r$ block, its rank is exactly $r$. Every vector in its kernel lifts to a regular scaled kernel vector $K$ by keeping the complementary entries fixed and solving the block. Then $v=\beta^{-h}D_\beta K$ satisfies $H_F(p)v=0$ for any integer $h$.

In particular, if $F=Ax^3+xQ(Y)+F_0(Y)$ ($A\ne0$) and the initial block omits $x$, choose a special kernel vector with $K_x=0$. The least-weight nonzero part $Q_{\min}$, if any, is annihilated at $P(0)$ by every special kernel vector with zero $x$-entry. Thus if on each weight space of allowed polynomials the simultaneous directional-derivative map is injective, $Q=0$ and $p_x=0$. For distinct-weight monomials $Y^\nu$ at nonzero coordinates this reduces to the logarithmic resonance test $\sum_i\nu_i K_i/P_i=0$ for every such vector.
\end{lemma}
\begin{proof}
Let $\nu$ be the least weight and set $F_\beta=\beta^{-\nu}F\circ D_\beta$.
It is regular on the arc, with Hessian
$\beta^{-\nu}D_\beta H_F(D_\beta P)D_\beta$ and $F_*(P(0))=0$.
The minors give the rank bound at the special point, and the Schur
complement vanishes along the arc. Fix the complementary coordinates
and solve the invertible block equations to lift a kernel vector.
The Hessian identity gives the unscaled vector.

Take $K_x=0$. The $x$-row gives $DQ(p)[v]=0$, and, decomposing
$Q=\sum_jQ_j$ by weight, the chain rule gives
$DQ_j(p)[v]=\beta^{j-h}DQ_j(P)[K]$.
Divide by $\beta^{j_0-h}$ for the least weight $j_0$ with
$Q_{j_0}\ne0$, and specialize. Each special kernel vector with
zero $x$-entry annihilates $Q_{\min}$. Injectivity gives $Q=0$.
Taking $K_x=1$ now gives $6Ap_xv_x=0$ with $v_x\ne0$, hence
$p_x=0$.
\end{proof}

\begin{corollary}[Cusp slope resonance]\label{cor:cusp-resonance}
In Lemma~\ref{lem:weighted-specialization} suppose the initial cubic, weights and center are
\[
 F_*=s^2w+st^2+y^2z+btz^2,\quad
 (0,4,4,3,2,8),\quad P_0=(1,T,X_0,-\lambda,-1,W),
\]
where $b\ne0$, the generic Hessian rank is at most four, and $F=-x^3+xQ+F_0$ with $F_0$ independent of $x$ and $Q$ supported on $tz,ty,t^2,wz,wy,wt,w^2$. Put $r=\lambda^2/b^2$. Either the cubic splits off $x^3$ and the arc lies in $x=0$, or
\begin{equation}\label{eq:resonant-slopes}
 r(r-1)(r-2)(r^2-3r+1)(r^2-5r+3)
 (2r^2-6r+3)(r^2-4r+2)=0.
\end{equation}
In particular a rational slope outside $\{0,1,2\}$ forces the split case.
\end{corollary}
\begin{proof}
The $s,t,y,w$ block has determinant $16$. With $K_x=0$ and
$K_z=1$, the block equations and the $z$-row give
$K_0=(0,b,0,-\lambda,1,-bT)$ and $T=b(1-r)$.
The equation $F_*(P_0)=0$ gives $W=b^2(-2+4r-r^2)$. Away from $r(r-1)(r^2-4r+2)=0$, divide the derivative of each monomial by its value:
it is the sum of the corresponding two logarithmic slopes
\[
 (K_i/P_i)_{t,y,z,w}=
 \left(\frac1{1-r},1,-1,\frac{1-r}{r^2-4r+2}\right).
\]
The monomials $tz,ty,t^2,wz,wy,wt,w^2$ have distinct
weights $6,7,8,10,11,12,16$. Their logarithmic derivative sums are
\[
\begin{array}{c|c|c}
 &\text{sum at }r&\text{sum at }r=9/16\\\hline
tz&r/(1-r)&9/7\\
ty&(2-r)/(1-r)&23/7\\
t^2&2/(1-r)&32/7\\
wz&-(r^2-3r+1)/(r^2-4r+2)&95/17\\
wy&(r^2-5r+3)/(r^2-4r+2)&129/17\\
wt&(2r^2-6r+3)/((1-r)(r^2-4r+2))&1056/119\\
w^2&2(1-r)/(r^2-4r+2)&224/17
\end{array}
\]
Outside \eqref{eq:resonant-slopes}, all coordinates and sums are
nonzero. The distinct weights give the splitting by the preceding
lemma. The quadratic discriminants $5,13,12,8$ are nonsquares,
so no other slope is rational.
\end{proof}

\begin{lemma}[Critical-value order and transverse jet]\label{eq:critical-jet}\label{eq:universal-cusp-jet}
For an analytic arc of plane cubics whose central cubic
is integral and singular, its discriminant order is the
order of the product of the local critical values at
the unique singularity, counted with multiplicities;
orders may be infinite if the discriminant is
identically zero. More generally, for a convergent
residual germ $h(x)=-x^{\mu+1}+\eta(x)$ with $\mu\ge1$,
$j>0$ and $\eta\in(\tau^j)$ in the ring of germs in
$(x,\tau)$, the norm of $h$ on its local critical
scheme has order $\mu j$ if $\ord h(0)=j$, and
$(\mu+1)j$ if $\ord h'(0)=j$ and
$\ord h(0)>(1+1/\mu)j$. For a perturbation
$f=y^2-x^{\mu+1}+O(\tau^e)$ with $e>0$ its transverse
critical value satisfies, as a germ in $x$,
\[
 h(x)=f(x,0)-\tfrac14 f_y(x,0)^2\pmod{\tau^{3e}}.
\]
For a node the critical value differs from the value at the original point by $O(\tau^{2e})$.
\end{lemma}
\begin{proof}
Morse elimination and preparation give a finite flat local
critical scheme of degree one at a node and two at a cusp
\cite[Chapter~I, Theorems~2.47--2.48]{GLS}. The norm of the
equation on this scheme is the discriminant up to a unit.
Independent constant and linear perturbations make the singularity
incidence smooth in coefficient space. Properness and uniqueness
of the central singularity identify its image with the discriminant
germ, whose generic member has one ordinary node (for a cusp,
$ux+v$ separates the critical values). Constant smoothing gives
multiplicity one for the norm and ordinary discriminant
\cite[p.~25, paragraph on discriminants]{Stagliano}. Their quotient
in the regular local analytic coefficient ring is a unit, even
after restriction to arcs tangent to the discriminant.

Weierstrass preparation gives $\mu$ critical roots specializing to
zero, with multiplicities. Split them after ramification, with
$\ord\tau=1$. The equation $h'=-(\mu+1)x^\mu+O(\tau^j)$ shows
that each has order at least $j/\mu$. If $\ord h(0)=j$, all
nonconstant terms of $h$ at the roots have higher order. The norm
therefore has order $\mu j$. If $a=h'(0)$ has order $j$, the
nonconstant perturbation of $h'$ is in $\tau^jx$; each root has
leading term satisfying $x^\mu=a/(\mu+1)$ and order $j/\mu$.
By the hypothesis on the constant term,
$h(x)=\mu ax/(\mu+1)+o(\tau^{(1+1/\mu)j})$ at each root,
giving norm order $(\mu+1)j$.

Finally solve the $y$-critical equation. Taylor expansion gives
$y=-f_y(x,0)/2+O(\tau^{2e})$; substitution gives the stated
congruence. Eliminating both variables at a node gives the nodal estimate.
\end{proof}

\subsection{Discriminant multiplicities at coincident factors}\label{sec:valuation}
\begin{proposition}\label{prop:valuation}
On any ordered complex analytic arc of generic Hessian rank four in $X^\circ$ specializing to rank three, the two factor discriminants have equal order at most $2\ord I_4(H)$.
\end{proposition}
\begin{proof}
Measure orders in the uniformizer of the ordered arc (they scale
uniformly under ramification). Both discriminants are units if the
central cubic is smooth. Otherwise its unique singularity $r$ is
a node or cusp. Choose position, normal and tangent coordinates
$s,w$ and $t,x,y,z$ with quadric $t^2$. A transverse linear shift
completes the square in $s$ in the $w$-terms:
\begin{equation}\label{eq:Qambient}
 F_X=s^2w+st^2+g+tB+t^2L+wQ+w^2U+c_0w^3,
\end{equation}
where $g,B$ are cubic and quadratic in the kernel variables,
$L,U$ linear and $Q$ quadratic in $(t,x,y,z)$.
The kernel polars of $g$ are independent by integrality.
They vanish at $r$, so basepoint-freeness of $\Theta$
gives $b=B(r)\ne0$; thus the residual linear map
$v=(t_0,x_0,y_0,z_0)\mapsto t_0B+D_{(x_0,y_0,z_0)}g$
is injective.

In the cuspidal case choose $g=y^2z-x^3$, $r=[0:0:1]$.
Shears of kernel coordinates by $t$ remove the
kernel polars $x^2,yz,y^2$ from $B$, leaving
$B=bz^2+cxy+dxz$. An $x$-shear by $w$ removes
$wx^2$ using $-x^3$, without changing the equation
on $w=0$ or terms in $s$. These are linear changes on the fixed cubic.

At the moving center $p=(1,v,w_0)$, the implicit equation
gives $w_0=O(v^2)$ and \eqref{eq:Qambient} gives
$F_w(p)=1+O(v^2)$, a unit. The tangent lift $s_{\rm dir}=0$,
$w_{\rm dir}=-\sum_i(F_i(p)/F_w(p))i_{\rm dir}$ has coefficients
$O(v)$ on $t$ and $O(v^2)$ on the kernel. Write
$q=A_qt^2+2t\ell+q_K$, $A_q=1+O(v)$, $\ell=O(v)$.
Normal lift and Schur correction on the kernel are quadratic,
so $M=t_0B+x_0g_x+y_0g_y+z_0g_z+O(v^2)$. By injectivity
and Lemma~\ref{lem:schur-arc},
\begin{equation}\label{eq:Schur}
 M=-u^2,\quad u=\alpha x+\beta y+\gamma z,\quad
 t=-\ell/A_q\pm u/\sqrt{A_q}.
\end{equation}
With $e=\ord u>0$ we have $\ord v=\ord M=\ord I_4(H)=2e$
and Schur error $O(\tau^{4e})$. The factor lifts satisfy
$t=\pm u+O(\tau^{2e})$, $w_{\rm dir}=O(\tau^{2e})$,
hence their cubics are $f_\pm=g\pm uB\pmod{\tau^{2e}}$
in kernel coordinates (frame changes are discriminant units).

Write $u=\tau^eu_0+O(\tau^{e+1})$. If $u_0(r)\ne0$, both perturbation constants have order
$e$, and transverse elimination affects only terms of order $\ge2e$.
Lemma~\ref{eq:critical-jet} gives order $e$ at a node and
$2e$ at a cusp. If $u_0(r)=0$, the initial Schur equation at $r$ forces the
leading coefficient of $t_0$ to vanish, leaving
$u_0^2=\pm D_ag$ for a kernel vector $a$.
Differentiating gives $H_g(r)a=0$. At a node its kernel
is the position line by the nondegenerate affine quadratic
and Euler's formula; its polar is rank two, not a square.
At a cusp the kernel $\langle x,z\rangle$ has polars
spanning $x^2,y^2$, so the square $u_0^2$ forces
$u_0\propto x$ or $u_0\propto y$.

At the cusp the Schur system modulo $\tau^{4e}$ is
\begin{equation}\label{eq:initial}
 3x_0=\alpha^2,\quad z_0=-\beta^2,\quad
 y_0=-\beta\gamma,\quad bt_0=-\gamma^2,\quad
 2\alpha\beta=(c/b)\gamma^2,\quad 2\alpha\gamma=(d/b)\gamma^2.
\end{equation}
If $\ord\alpha=e$ and $\ord\beta,\ord\gamma>e$, the last relation
gives $\ord\gamma\ge3e$ because $2\alpha-(d/b)\gamma$ has order
$e$; the preceding relation gives $\ord\beta\ge3e$. On $z=1$ the leading perturbation
is $\pm\alpha xB(x,y,1)$. After transverse elimination
$h_\pm+x^3\in(\tau^e)$, $\ord h'_\pm(0)=e$ by $b\ne0$,
and $\ord h_\pm(0)\ge2e>3e/2$.
The second norm formula of Lemma~\ref{eq:critical-jet}
with $\mu=2$ gives order $3e$ for both discriminants.

It remains to consider $\ord\beta=e$ and
$\ord\alpha,\ord\gamma>e$. The ideal $J=(\gamma,\beta^2)$
has order $j=\min(\ord\gamma,2e)>e$, with $\ord0=+\infty$.
The fifth congruence gives $\ord\alpha\ge
\min(2\ord\gamma-e,3e)\ge j$, and the first four give
$z_0=-\beta^2+O(\tau^{4e})$ with other entries of $v$
of order $>2e$. The ordered arc needs no further
ramification. The linear term of $\ell(r)$ comes only
from $tB$ at $z_0$, so $\ell(r)=-b\beta^2+o(\beta^2)$.
Since $A_q=1+O(\tau^{2e})$, at $r$ we get
$t=b\beta^2\pm\gamma+o(\beta^2)$ and normal lift
$o(\beta^2)$. Hence
\[
 f_\pm(0,0)=b^2\beta^2\pm b\gamma+o(\beta^2),
 \qquad f_{\pm,y}(0,0)=\pm b\beta+O(\tau^{2e}).
\]
On the germ $y=0$ the factor and normal lifts have $t,w$
in $J$ since $\alpha,\gamma\in J$ and $\ell=O(\tau^{2e})$.
Thus $f_\pm(x,0)+x^3\in J$; the transverse correction
is of order $\ge2e$, so Lemma~\ref{eq:critical-jet} gives
$h_\pm+x^3\in J$ and
\[
 h_\pm(0)=\pm b\gamma+\tfrac34b^2\beta^2+o(\beta^2).
\]
Both constants have order $j$, except when
$\ord\gamma=2e$ and the limit $\lambda=\gamma/\beta^2$
equals $\pm3b/4$. Otherwise the first norm formula gives order $2j\le4e$ for both.

Suppose now that a cancellation occurs. The congruences give
$\alpha=O(\beta^3)$ and
\[
 z_0=-\beta^2+O(\beta^4),\quad
 y_0=-\lambda\beta^3+o(\beta^3),\quad
 x_0,t_0=O(\beta^4),\quad w_0=O(\beta^8).
\]
Indeed all terms at $w_0=0$ of the affine cubic have
order at least $8e$, and the coefficient of $w_0$ is a unit.
Rescale by $\beta$, which need not be a uniformizer, with weights $(0,4,4,3,2,8)$. The initial cubic is
$s^2w+st^2+y^2z+btz^2$ and the scaled center has
$s=1,y=-\lambda,z=-1$ in the limit.
The $x$-terms are $-x^3+xQ_1$, with $Q_1$ supported
on $tz,ty,t^2,wz,wy,wt,w^2$ by the normalizations.
Lemma~\ref{lem:weighted-specialization} and
Corollary~\ref{cor:cusp-resonance} exclude the slope
$r=\lambda^2/b^2=9/16$ unless the cubic splits off $x^3$
and the arc lies in $x=0$. This would place the arc in a rank-one kernel hyperplane
excluded from $X^\circ$. Hence both orders agree and are at most $4e=2\ord I_4(H)$.
\end{proof}

\subsection{Existence of a boundary point}
\begin{theorem}[A boundary point over an extension of bounded degree]\label{thm:boundary}\label{cor:boundary}\label{cor:boundary-degree}
For a smooth geometrically plane-free cubic fourfold over a characteristic-zero field $k$, there is an extension $K/k$ of degree at most $3780$ and a point of Hessian rank four with direction curve the reduced union of two geometrically integral plane cubics, at least one singular, both defined over $K$. The rank-at-most-four Hessian locus on $X$ has local dimension one there. In the geometrically cyclic case the point is off the branch and the bound is $2160$.
\end{theorem}
\begin{proof}
Normalize a $k$-irreducible component of degree $d$ of the reduced
curve $D$ in Lemma~\ref{lem:rankfourdim}, obtaining $B$.
The loci descend intrinsically; sum degrees over the geometric
components of $B$. On the finite normal ordered-factor cover,
collisions occur exactly at rank-three centers; the generic centers
have rank four in $X^\circ$. Proposition~\ref{prop:valuation} bounds
the product discriminant order there by $4\ord I_4(H)$. Unless a discriminant
vanishes identically on some component, Proposition~\ref{prop:tangent-budget}
with $c=4$ gives a product line of degree $72d$, or $36d$ for
each factor by the involution. The residual degree of either is at least
\[
 36d-4(4d-2\deg\det K^\vee)=20d+8\deg\det K^\vee>0,
\]
since the saturated Hessian kernel $K$ is a subbundle of the
trivial bundle. Thus there is a closed point off the collision locus
of residue degree at most $36d$, or $2d$ in the identically zero
case. Lemma~\ref{lem:rankfourdim} gives the local dimension and
$d\le105$ ($d\le60$ in the cyclic case), yielding bounds $3780$
and $2160$.

For arbitrary $k$ of characteristic zero, descend the data to a
finitely generated subfield embedded in $\C$. Divisorial orders
are unchanged by algebraically closed extension and agree with
analytic orders. Selection is algebraic over $k$ and uses only
its infinitude, so the bounds are unchanged.
\end{proof}
\bigskip
\section{Genus-two families and potential density for cubic fourfolds}\label{sec:simp}\label{sec:weighted}
\bigskip
In this section, we prove Theorem~\ref{thm:geom} and finish the potential density
arguments. 

Starting from the boundary point of Section~\ref{sec:hessian},
we move the center on the fixed cubic to smooth the direction
quadric while retaining exactly two nodes of the direction curve
(Appendix~\ref{app:degenerations}). The curves are integral with
genus-two normalizations. Residual lines and a differential argument
give a covering family of their Jacobian torsors on $F(X)$.
For plane-free cubics, Theorem~\ref{thm:universal} then applies to
Voisin's self-map.

\subsection{The residual construction from a marked node}

The residual-line construction and genus-two abelian model are
classical \cite[Section~1]{AV}; we need dominance on the fixed cubic.
For an integral nodal cubic threefold $Y=H\cap X$, projection from
a node gives a rational smooth model $Y'$, so $H^{3,1}(Y')=0$.
As in \cite[Section~1]{AV}, the Beauville--Donagi incidence
formula \cite[Proposition~4 and Section~3]{BD} gives isotropy of
the surfaces of lines on $Y$: on resolutions the pullback of the
$(3,1)$-class of $X$ factors through $Y'$. The Gauss map of a smooth
cubic is finite, since it pulls back $\mathcal O(1)$ to $\mathcal O_X(2)$;
hence a general point on any such line is smooth on $Y$.

\begin{proposition}[Residual evaluation and the characteristic space]\label{prop:residual-eval}
Let $X$ be a smooth cubic $n$-fold, $n\ge4$, and $B$ a smooth
geometrically integral surface with a map to the dual
projective space whose differential is injective at general
points. Suppose the general hyperplane sections $Y_b=H_b\cap X$
are geometrically integral and have a marked ordinary node
$p_b$. In the projective space of directions at $p_b$ in $H_b$,
write their equations as $zq_b(x)+c_b(x)=0$, where $q_b$ is
nondegenerate. Assume a smooth projective geometrically
integral-fiber family $\mathcal D\to B$ of relative dimension
$n-3$ birationally parametrizes, on general fibers, a
geometrically integral spanning direction variety
\[
                  D_b\subset\{q_b=c_b=0\}
                         \subset\Pj^{n-1}.
\]
Thus its directions parametrize lines actually contained in
$Y_b$, not merely tangent directions. Then the relative
symmetric-square residual evaluation
$\operatorname{Sym}^2_B\mathcal D\ra F(X)$ is dominant,
generically finite, and birational onto its image on general
fibers. A general evaluated line avoids the characteristic
space $P_b$ cut out in $H_b$ by the two independent
hyperplane derivatives. In particular it avoids all
simultaneously marked tangency points and is disjoint
from any fixed contained linear subspace of $P_b$.
For cubic fourfolds it is fiberwise isotropic; for genus-two
direction families it induces the relative degree-two
Picard evaluation.
\end{proposition}
\begin{proof}
The two independent hyperplane derivatives cut out a
$\Pj^{n-2}=P_b\subset H_b$. Differentiating $h_b(p_b)=0$ gives
$\dot h_b(p_b)=0$ because $h_b(\dot p_b)=0$. Thus $P_b$ contains
all tangency marks and any fixed contained linear space.
Its directions from $p_b$ form $R_b\cong\Pj^{n-3}$.

Since $D_b$ spans, projection from $R_b$ to $\Pj^1$ is nonconstant;
the secant of a general pair misses $R_b$. Nondegeneracy and
spanning give $q_b(d_1,d_2)\ne0$. On their plane $\Pi$ the equation
is $st(az+bs+ct)$ with $a\ne0$. The residual line $\ell$ avoids
$p_b$, hence $P_b$ since $\Pi\cap P_b=\{p_b\}$. Conversely, $\ell$
determines $\Pi=\langle p_b,\ell\rangle$ and the unordered residual
pair, proving fiberwise birationality.

The vertical differential is injective at a general smooth
unordered pair. For a vector in the kernel of the total differential,
$\dot\ell=0$ gives $\dot h|_\ell=0$ by incidence; also
$\dot h|_{P_b}=0$. The disjoint spaces $\ell$ and $P_b$ span $H_b$,
so the immersion assumption gives $\dot b=0$. Vertical injectivity
then forces the vector to vanish. Source and target
have dimension $2n-4$; the Fano scheme is smooth and geometrically
connected \cite[Theorem~(1.3), Corollary~(1.12), Theorem~(1.16)(i)]{AK},
hence integral. Full rank proves dominance and generic finiteness.

In dimension four we have isotropy by the preceding argument.
A direction curve with genus-two normalization spans $\Pj^3$:
plane sections of the smooth quadric have degree at most two
and rational components. Riemann--Roch gives $h^0(L)=1$ away
from $K_C$, so $\operatorname{Sym}^2 C\to\operatorname{Pic}^2 C$
is birational, also on the generic fiber of the relative map.
The symmetric constructions descend.
\end{proof}

\subsection{Local deformations and marked nodes}
\begin{lemma}[Critical values, suspension and partial normalization]\label{lem:markedcomponent}\label{lem:persistent-nodes}\label{lem:externalcompare}
{\raggedright
\begin{enumerate}
\item Distinct ordinary nodes continue as unique critical sections; their value differentials are evaluations of coefficient variations at the original nodes. Independent differentials give exact local smoothing coordinates. For a smooth projective variety in $\Pj^n$ with finite hyperplane tangency incidence over the dual space, the incidence of exactly $r$ ordered ordinary nodes at linearly independent marks is smooth of dimension $n-r$, locally immersed in the dual space. Its connected analytic subsets lie in single algebraic components.
\item Off the singular locus of the direction quadric at a
singular center, singular direction-curve points correspond
bijectively to hyperplane-section singularities other than
the center over those directions. Their local equations
differ by a nondegenerate quadratic summand in two
variables. In particular an external node or cusp of the
direction curve yields an ordinary node or an $A_2$
singularity of the hyperplane section. In a family of
hyperplanes near $H_0$, these threefold hypersurface germs
admit prepared equations, after splitting off the two
extra Morse variables,
$xy=b$ or $y^2=x^3+ax+b$.
The functions $a,b$ may be chosen analytic in the
hyperplane parameters alone, vanishing at $H_0$, and
the differential of $b$ is evaluation of the hyperplane
variation at the original external singular point
(up to a nonzero scalar). Consequently
$H-H_0\in(\epsilon^m)$ implies $a,b\in(\epsilon^m)$,
even if a moving choice of center in the hyperplane
has lower-order variation.
\item In an ambient scheme flat over the base, a relative complete
intersection whose defining equations form a regular sequence on the
fiber is flat locally along that fiber. In a flat nodal curve over a
reduced base, persistent marked nodes can be separated simultaneously
by blowing up their sections, a finite modification compatible with
base restriction. The result is smooth at the separated branches.
\end{enumerate}
}
\end{lemma}
\begin{proof}
For (1), the invertible spatial Hessians give unique continuations
of the critical points by the implicit function theorem. The
spatial derivatives vanish there, so the value differentials
are evaluations of coefficient variations, independent modulo
the hyperplane equation by linear independence of the marks.
Their zero locus is smooth of codimension $r$, with unique
continued marks. Properness and finiteness of the singular
incidence exclude further singularities. Analytic comparison
gives algebraic smoothness and immersion; the components of a
smooth scheme are disjoint.

For (2), where $dq\ne0$, use direction coordinates $s=q,x,y$.
Shift $Z$ by $(c(s,x,y)-c(0,x,y))/s$ to obtain
$Zs+c(0,x,y)$. The critical equations in $(Z,s)$ have a unique
solution, giving the suspension. At an external mark vary the
hyperplane on a fixed smooth ambient chart. Relative Morse elimination
and cusp preparation \cite[Chapter~I, Theorem~2.47;
Chapter~II, Corollary~1.17]{GLS} give parameters depending only on
the hyperplane, with constant differential given, up to a unit,
by evaluation modulo the spatial Jacobian ideal. A variation
of order $m$ thus gives $a,b$ of order at least $m$, with $b$
equal to its linear evaluation modulo $\epsilon^{2m}$.
A nonzero leading order-$m$ evaluation smooths the external node
or cusp: in the latter case $\ord(4a^3)>\ord(27b^2)=2m$.

For (3), flatness follows from the fiberwise regular-sequence
criterion. The relative nodal chart is \'etale locally $ab=s$
\cite[Tag~0CBY]{Stacks}, with $s=0$ by persistence and reducedness.
Blow up $(a,b)$: Rees saturation kills $b/a$ in the $a$-chart
and $a/b$ in the other. These smooth branch algebras have disjoint
union finite over the nodal algebra, compatibly with reduced base
restriction. Blowing up the disjoint sections gives the required
projective modification, unchanged elsewhere.
\end{proof}

Since $X$ contains no plane, every hyperplane section is geometrically integral: a linear factor would
give a $\Pj^3$.
Three distinct singular points cannot be collinear:
the quadratic partials would vanish along their line,
contrary to the finite Gauss map. Hence the three
evaluations are independent, and by
Lemma~\ref{lem:markedcomponent} the incidence
$\mathcal I_X^\circ$ of exactly three ordered nodes
is smooth of dimension two and locally immersed
in the dual, whenever nonempty.

At a plane-free boundary of Theorem~\ref{thm:boundary}, choose coordinates
\[
 F_X=Zuv+c_3(u,v,x,y)+wQ(Z,u,v,x,y,w),\quad Q(p)\ne0,
 \quad p=[1:0:\cdots:0].
\]
The integral plane factors meet along the roots of the
nonzero binary cubic $g=c_3(0,0,x,y)$ (otherwise the
factor line spans a plane on $X$ with $p$).
At any such root $d(uv)=0$ and $dc_3\ne0$: if both
vanished the whole ruling through $p$ would be singular
in $Zuv+c_3$, against finiteness of the Gauss map.
Hence the two plane cubics cannot both be singular
there, nor is any noncentral section singularity over
that direction. At a simple root, the two branches are smooth and transverse in the plane obtained by
local elimination.

Away from the factor line, Lemma~\ref{lem:externalcompare} identifies
external singularities by suspension. Each integral plane cubic
has at most one singularity, a node or cusp. A singular branch
on the factor line requires a repeated root of $g$; at its unique
possible repeated root at most one branch is singular. This gives
seven configurations \cite[Section~3, Table~3]{Vik}, with no
condition on external singularities.
\[
\begin{array}{c|ccc}
\text{intersection partition}&\text{smooth branches}&\text{one nodal}&\text{one cuspidal}\\\hline
1+1+1&D_4&-&-\\
2+1&D_5&D_6&D_7\\
3&E_6&E_7&E_8 .
\end{array}
\]
In the singular-branch columns only the other branch can be externally singular.

In the columns with a singular branch, denote that branch by $C_v=(u=0)$.
Place the external singular directions on the $u$- or
$v$-axis by shearing $x,y$ by $u,v$, and independently
shear $Z$ by $u,v$ to place the actual section singularities
on those axes for the Gauss evaluations of Appendix~\ref{sec:ext}.
These invertible changes fix the center and factor line,
changing $Zuv$ only by cubic multiples of $uv$.
Only the $u$-axis may be external in the singular-branch
columns.

\subsection{Integrality and genus of the direction curves}\label{sec:gooddirections}
On a smooth direction quadric $\Pj^1\times\Pj^1$, a $(3,3)$
cubic section with at most four ordinary nodes and no other singularities
is integral for plane-free $X$. Isolated singularities give
reducedness. A line component spans a plane on $X$ with the center; a
conic spans a quadric cone in a $\Pj^3$ with the center, whose
equation divides the restricted cubic, leaving a residual plane
or all of $\Pj^3$ in $X$. Thus every component has degree at least
three. Reducibility forces two components of bidegrees $(1,2)$
and $(2,1)$, since an integral curve with a zero entry is a ruling
line. Their intersection number five would give five transverse
nodes, a contradiction. Adjunction gives arithmetic genus four;
with two nodes the connected normalization has genus two.
We use this criterion only on punctured fibers.

\subsection{Weighted tangent equations and local smoothing}
One weighted construction handles the six repeated-root cases.
The appendix gives the normal forms and calculations; we lift
them to the fixed cubic and control the singularities.

\begin{lemma}[Weighted rescaling of the tangent equations]\label{lem:weights}
For a smooth cubic $F=Zq_2+c_3+wQ$ at $p$ as above, assume $q_2$ is weighted homogeneous of weight $D+\kappa$ and $c_3=\sum_{j\ge D}c_j$ for nonnegative integral direction weights $d_i<D+2\kappa$ and positive integers $D,\kappa$. Set $p_i=\epsilon^{d_i+\kappa}P_i$ in $Z=1$, solving $F=0$. In the tangent lift with $Z_{\rm dir}=0$ and $i_{\rm dir}=\epsilon^{d_i}D_i$, the divided direction equations are jointly holomorphic and
\begin{align}
 \epsilon^{-(D+\kappa)}q_{p_\epsilon}
 &=q_2(D_i)+\sum_iP_i\partial_i c_D(D_i)+O(\epsilon),\label{eq:weightsq}\\
 \epsilon^{-D}c_{p_\epsilon}&=c_D(D_i)+O(\epsilon).\label{eq:weightsc}
\end{align}
The normalized Gauss gradient has
\begin{align}
 F_i(p_\epsilon)&=\epsilon^{D+2\kappa-d_i}(G_i(P)+O(\epsilon)),\quad
 G_i=\partial_i(q_2+c_D)(P),\label{eq:weightedgrad}\\
 F_Z&=O(\epsilon^{D+3\kappa}),\quad F_w=Q(p)+O(\epsilon).\notag
\end{align}
\end{lemma}
\begin{proof}
Rescale the affine equation:
\[
 \widehat F_\epsilon(P,W)=\epsilon^{-(D+3\kappa)}
 F(1,\epsilon^{d_i+\kappa}P_i,\epsilon^{D+3\kappa}W)
 =q_2(P)+c_D(P)+Q(p)W+O(\epsilon).
\]
Omitted terms have positive integral $\epsilon$-order, from
higher cubic weight or a further positive center weight in a
$w$-term. The expression is holomorphic even if $d_i=0$.
Since $Q(p)$ is a unit, solve for $W=W_\epsilon(P)$ near every
finite scaled center. The chain rule gives
$F_i=\epsilon^{D+2\kappa-d_i}\widehat F_{P_i}$ and
$F_w=\widehat F_W$; Euler's identity on $F=0$ gives the stated
bound on $F_Z$.

In scaled coordinates the tangent lift is $(D_i,\dot W)$, with
$\dot W=-\sum_i\widehat F_{P_i}D_i/\widehat F_W$.
Applying the center scaling and multiplying by $\epsilon^{-\kappa}$
gives the unscaled tangent vector, with $w$-entry
$\epsilon^{D+2\kappa}\dot W$. For $j=2,3$ its degree-$j$ Taylor
coefficient in $F$ is $\epsilon^{D+(3-j)\kappa}$ times that
in $\widehat F_\epsilon$. At scale zero the linear term
$Q(p)W$ contributes neither coefficient; the others are
$q_2(D_i)+\sum_iP_i\partial_i c_D(D_i)$ and $c_D(D_i)$.
This proves the formulas, holomorphically in the parameters.
\end{proof}

\begin{lemma}[Weighted lifting and control at infinity]\label{lem:exactlifting}
\begin{enumerate}
\item An initial equation linear in a variable with unit
coefficient can be eliminated locally in the scaled
equations by analytic substitution. In each of the
six models in the appendix the elimination is
valid on the scale-one affine exceptional chart
in neighborhoods of every finite point, and the
divided residual equation there is its stated
initial polynomial plus $\epsilon$ times a
holomorphic function of the variables and parameters
(up to multiplication by a unit or the indicated
analytic change of coordinate). Independent
critical-value differentials permit simultaneous
exact prescriptions for ordinary nodes, including
nonzero smoothing values.
\item Let a one-parameter analytic planar deformation
$J(x,y,\epsilon)=0$ have no monomial of weighted
degree less than $M$, for positive integer weights
$(a,b,1)$. Assume that its degree-$M$ initial form
is not zero, and that its restriction at
$\epsilon=0$ has simple roots in the ratio charts
of the weighted projective line at infinity.
The weighted strict transform is proper over the
original germ and flat over the parameter disc
near the exceptional curve. The scale-one chart
has divided equation
$\epsilon^{-M}J(\epsilon^a X,\epsilon^b Y,\epsilon)$.
At each simple infinity root its attachment
has local quotient coordinates $uv=\epsilon^m$:
$m=\gcd(a,b)$ for a nonzero finite ratio, $a$
at zero in the $x$-chart, and $b$ at the vertical
root. For holomorphic auxiliary parameters these
descriptions remain valid after analytic
parameter substitution provided the divided
central equation remains nonzero and the
simple infinity roots persist. No assertion
that normalization commutes with an arbitrary
nonreduced base change is required.
\end{enumerate}
\end{lemma}
\begin{proof}
For (1), on $T=1$ the initial divided cubic is $U+f(X,V,1)$.
The implicit function theorem eliminates $U$; uniqueness gives
the unscaled solution for $\epsilon\ne0$. The initial residual
equation is that of Appendix~\ref{app:normalforms}; in the square
rows $W=U-V$ has derivative $-2$ in $V$. Independent value
differentials give exact prescriptions by Lemma~\ref{lem:markedcomponent}.

For (2), take the normalized blowup of
$(x^{N/a},y^{N/b},\epsilon^N)$ for a common multiple $N$
of $a,b$. It is proper and is an isomorphism off the origin.
Its $x$-chart is the cyclic quotient
\[
 x=\lambda^a,\quad y=\lambda^bY,\quad\epsilon=\lambda E,
 \qquad
 (\lambda,Y,E)\mapsto(\zeta\lambda,\zeta^{-b}Y,\zeta^{-1}E),
 \quad\zeta^a=1.
\]
Indeed, the ordinary blowup ratios are powers of $Y,E$.
The power relations give a finite extension, with normal invariant
ring birational to the chart. Interchanging $x,y$ gives the other
chart \cite[Section~6.1 and Theorems~6.2--6.3]{HassettStable}.
Divide by $\lambda^M$. At a simple ratio root $Y_0$ on
$\lambda=E=0$ we may eliminate $Y$ equivariantly. The stabilizer
has order $m=\gcd(a,b)$ if $Y_0\ne0$, and $m=a$ otherwise.
Its characters on $\lambda,E$ are opposite and primitive, so the
quotient has coordinates $u=\lambda^m,v=E^m,\epsilon=\lambda E$
with $uv=\epsilon^m$ ($m=b$ at the vertical root).
These charts are flat and have smooth punctured fibers.

The scale-one divided equation is nonzero modulo $\epsilon$.
Its hypersurface ring is $\epsilon$-torsion-free: reducing
$\epsilon g=J_{\rm div}h$ gives $h\in(\epsilon)$. This chart is
flat over the disc and is the closure of its punctured part.
The strict transform is closed in the proper modification.
The same computations apply after the stated parameter substitutions.
\end{proof}

\subsection{Completion of the plane-free construction}

\begin{proof}[Proof of Theorem~\ref{thm:geom}]
Let $p$ be a boundary point of Theorem~\ref{thm:boundary}.
We work on the fixed cubic over $\C$ near $p$.
In the $D_4$ case the two retained critical values define a smooth
surface of centers on which the third crossing value $h$ is not
identically zero (Appendix~\ref{sec:D4}). A general linear arc in
local coordinates avoids $h=0$ and the external evaluation
hyperplanes. It smooths the quadric, the third crossing and all
external singularities (Appendix~\ref{sec:ext}).

For each repeated-root case, Lemma~\ref{lem:weights} and
Appendix~\ref{app:normalforms}--\ref{app:D5E6} give a nondegenerate
Schur form and the listed affine ordinary nodes at scale zero.
For $E_8$ prescribe $(0,0,\delta)$ with $\delta\ne0$ small;
the compact check in Appendix~\ref{app:attachments} leaves exactly
two nodes. Lemma~\ref{lem:exactlifting} retains the prescribed
values exactly, and nondegeneracy and external nonvanishing are
open. The implicit center graph keeps the centers on $X$, and
the direction quadric is smooth for nonzero parameter.

The $(2,3)$ direction family is projective and flat near the
central fiber by the fiberwise regular-sequence criterion (neither
factor divides the cubic). At a repeated root use the proper
weighted planar modification of Appendix~\ref{app:attachments},
glued by the identity off its center and an isomorphism on
punctured fibers. The compact special fiber has smooth points,
retained Morse nodes, simple attachments $uv=\epsilon^m$,
remaining simple crossings, and possibly external nodes or cusps.
Attachments are smooth off zero; Appendices~\ref{app:attachments}
and~\ref{sec:ext} smooth the last two types, by suspension at
external points. Uniqueness of the Morse sections and properness
exclude further singularities on small punctured fibers. For
$D_4$ this properness argument needs no modification.

We have obtained a $(3,3)$ curve on a smooth quadric with exactly
two ordinary nodes, hence integral with normalization of genus two
by Section~\ref{sec:gooddirections}. The center is an ordinary
node, and the position derivative puts every other section
singularity over $q=c=0$. Since $dq\ne0$ there, the suspension
correspondence is bijective. Thus the section has exactly three
ordinary nodes.

Finiteness and properness of the singular incidence and simplicity
of the marks make the absence of further singularities open in
the incidence of ordered ordinary tangencies. The arcs give
nonemptiness; Lemma~\ref{lem:markedcomponent} gives smoothness,
dimension two and local immersion in the dual. Choose a geometric
component and a smooth nonempty open $B$. Its flat projective
direction family has the other two marks as disjoint nodal sections.
Separating them by Lemma~\ref{lem:persistent-nodes} gives the smooth
projective genus-two family. Proposition~\ref{prop:residual-eval}
gives the required Picard evaluation.

The complex arcs prove only nonemptiness. Over a finitely generated
field of definition of $X$, the incidence, component, open and
marked modification descend after finite extension by faithful
base change and finite presentation. Smoothness, geometric
integrality and evaluation degrees are geometric, giving the
theorem after extension of scalars.
\end{proof}

\subsection{Proof of the potential density statements}\label{sec:application}

\begin{proof}[Proof of Theorem~\ref{thm:main} and Corollary~\ref{cor:LLSvS}]
By Beauville--Donagi \cite{BD}, $F=F(X)$ is of $K3^{[2]}$-type.
If $X$ contains a geometric plane $P$, define it after finite
extension. Denote by $g$ the Pl\"ucker class and by $\tau$ the
incidence class of $P$. The primitive anti-isometry
\cite[Proposition~6]{BD} (see also \cite[Section~3.3.1]{MacriStellari})
gives
\[
 q(g)=6,\qquad q(g,\tau)=2,\qquad q(\tau)=-2.
\]
Indeed, let $h=c_1(\mathcal O_X(1))$ and $I$ be the incidence map.
The anti-isometry and $I(h^2)=g$ give
$q(I(a),I(b))=-(a\cdot b)+(a\cdot h^2)(b\cdot h^2)$.
The intersection numbers of $h^2,[P]$ are $3,1,3$, the last from
$c(N_{P/X})=(1+h|_P)^3/(1+3h|_P)$.
Hence $g-\tau$ is a nonzero rational isotropic algebraic class.
The proof of \cite[Corollary~4.9]{Gong} therefore applies directly,
without the appeal to Meyer's theorem.

If $\rho(F_{\bar k})\ge5$, we apply \cite[Corollary~4.9]{Gong} directly.
It remains to treat the plane-free case with smaller Picard rank.
Use the Voisin map \cite[Section~4.2]{VoisinK}.
On the fixed cubic, a general line $L$ is of the first type:
the universal line evaluation is dominant (the quadric and cubic
of directions through each point meet), so generic smoothness
makes the normal bundle of a general line generically generated by
global sections. Its summands have degree at most one and total
degree one, hence $N_{L/X}\cong\mathcal O(1)\oplus\mathcal O^2$.
The one-dimensional space $H^0(N_{L/X}(-1))$ gives the unique
plane tangent along $L$, with section cycle $2L+f(L)$, since $X$
contains no plane. The incidence action of the universal
plane-section cycle on the Grassmannian of planes kills
$H^{3,1}(X)$, as the Grassmannian has no holomorphic two-forms.
Pulling back this cycle along the tangent-plane map gives
$2\sigma+f^*\sigma=0$ by the Beauville--Donagi incidence formula.
Thus $f$ is dominant and $\deg f=16$, by Lemma~\ref{lem:similitude}.

By Theorem~\ref{thm:geom}, the projective Jacobian torsor
$\operatorname{Pic}^2(\mathcal C/B)$ has dominant generically
finite, fiberwise isotropic evaluation. It is the covering
Lagrangian abelian-surface family required in
Theorem~\ref{thm:universal}. Since $b_2(F)=23$, we obtain
potential density.

For the eightfold, Voisin \cite[Proposition~4.8]{VoisinCoisotropic}
constructs the dominant degree-six rational map
\[
                F(X)\times F(X)\ra Z(X)
\]
for smooth plane-free $X$. The construction is algebraic in
pairs of general lines and their residual curves, hence defined
over the ground field or a finite extension. After a finite
extension, the rational points of $F(X)$ are dense. Their product
meets the regular domain densely and has dense image in $Z(X)$.
\end{proof}
\bigskip
\appendix
\section{Explicit local smoothing on the fixed cubic}\label{app:degenerations}
\bigskip
In this appendix, we give the local calculations for Theorem~\ref{thm:geom}.

For repeated roots, weighted limiting equations give a
nondegenerate tangent quadric, nodes with independent critical
values, and simple attachments at infinity. We check that all
other crossings and external singularities smooth. For three
distinct intersections we use ordinary Morse coordinates.

\subsection{Normal forms and weighted elimination}\label{app:normalforms}
For the six repeated-root cases, choose the following weights.
Let $c_D$ denote the weighted initial part of $c_3$, and $T$ the
scaled $y$-coordinate of weight zero. The relation $d_u+d_v=D+\kappa$
gives $Zuv$ the weight required in Lemma~\ref{lem:weights}.
\[
\begin{array}{c|rrrrr|l}
 &d_x&d_v&d_u&D&\kappa&c_D(U,V,X,T)\\\hline
D_5&1&2&2&2&2&X^2T+(U+V)T^2\\
E_6&1&3&3&3&3&X^3+(U+V)T^2\\
D_6&1&1&2&2&1&X^2T+UT^2+V^2T\\
D_7&3&2&6&6&2&X^2T+UT^2+V^3\\
E_7&1&2&3&3&2&X^3+UT^2+XVT\\
E_8&2&3&6&6&3&X^3+UT^2+V^2T .
\end{array}
\]
The repeated root is $[x:y]=[0:1]$; in the double-root cases the simple root is $[1:0]$.

Normalize the binary cubic on the factor line to $x^dy^{3-d}$,
$d=2,3$. If both branches are smooth at the repeated root,
the coefficients of $uy^2$ and $vy^2$ are nonzero, since the
derivative along the factor line vanishes there. The only monomials of weight $d$ for weights $(d_x,d_u,d_v)=(1,d,d)$,
apart from monomials absent in the binary
cubic, are $x^dy^{3-d},uy^2,vy^2$. This
gives the first two rows.

Otherwise $C_v=(u=0)$ is singular at the root and the other
branch is smooth, so $vy^2$ has coefficient zero and $uy^2$
nonzero. Assign weight $D$ to $u$. For $d=2$, the tangent
quadratic of $C_v$ on $y=1$ is $x^2+a xv+bv^2$. Shear $x$
by a multiple of $v$ to obtain $x^2+b'v^2$, without changing
$g$ on the factor line. At a node $b'\ne0$, giving initial part
$x^2y+b'v^2y$ in weights $(1,1)$. At a cusp $b'=0$, and the
coefficient of $v^3$ is nonzero, for otherwise the cubic on
$u=0$ would be divisible by $x$, contrary to integrality. Weights $(3,2)$ then give
$x^2y+b''v^3$ with the other cubic
monomials of higher weight. When $d=3$, the tangent quadratic on $C_v$ is
$a xv+bv^2$. A node requires $a\ne0$,
and weights $(1,2)$ give $x^3+a xvy$.
A cusp requires $a=0,b\ne0$ (the tangent
cone is a nonzero square), and weights
$(2,3)$ give $x^3+bv^2y$.
All other terms involving $u$ have higher weight, including
the placement terms in both $u,v$ since $d_u+d_v=D+\kappa$.
This accounts for all terms of lower weight. Diagonal rescalings
over $\C$ normalize the nonzero coefficients, including that
of $Zuv$. These are all invertible linear changes of the fixed
ambient coordinates. The $x$-shear by $v$ fixes the external
$u$-axis point; the $v$-axis is not an external mark in the
singular-branch cases.

\begin{lemma}[Linear elimination and gradient interpolation]\label{lem:linear-elimination}
Write every weighted initial cubic as $UT^2+f(X,V,T)$ and put $(P_y,P_x,P_v,P_u)=(R,A,B,C)$. With $V=Y$ the eliminated equation and its Schur form are
\begin{align*}
 G&=(Y+2R)f(X,Y,1)-(Rf_T+Af_X+Bf_V)(X,Y,1)-C,\\
 S&=(Rf_T+Af_X+Bf_V)(X,-2RT,T)+CT^2.
\end{align*}
The tangent quadratic is nondegenerate exactly when $S$ is. At any distinct ordinary nodes, the critical-value differential in $(R,A,B,C)$ has rows
\[
 (2f-f_T,-f_X,-f_V,-1)(X_i,Y_i,1).
\]
Thus independence of selected node values is a single affine interpolation test on the corresponding gradient coordinates, also after restriction to a linear parameter subspace. At fixed $R$ it suffices that the node images under $(f_X,f_V)$ be affinely independent. 

For $f=X^dT^{3-d}+VT^2$ put $D_0=B+C$, $W=U-V$. Equivalently the equation and Schur form are
\begin{align*}
 W^2&=X^{2d}+4(1-d)RX^d+4dAX^{d-1}+4D_0,\\
 S&=R\partial_T(X^dT^{3-d})+A\partial_X(X^dT^{3-d})+(D_0-4R^2)T^2.
\end{align*}
\end{lemma}
\begin{proof}
By \eqref{eq:weightsq}, the initial quadric is
$U(V+2RT)+Rf_T+Af_X+Bf_V+CT^2$, and the cubic is $UT^2+f$.
On $T=1$ eliminate $U=-f$ and change the sign to obtain $G$.
Replace $V$ by $V+2RT$; the hyperbolic block in $U,V$ is
invertible and its residual form is the restriction of the terms
independent of $U$ to $V=-2RT$, namely $S$.
Differentiating $G$ at the critical sections gives the displayed
rows, since the spatial derivatives vanish. At fixed $R$ the
rows are independent precisely when the gradient coordinates
are affinely independent.

In the square cases $U+V=-X^d$, so $W=-X^d-2V$ is an invertible
coordinate. Substitution gives the stated square equation up to
a nonzero scalar, and the same Schur restriction gives $S$.
\end{proof}

\subsection{The local models and their critical values}\label{app:D5E6}\label{app:D6D7}\label{app:E7E8}

Use the following scaled centers in the notation of
Lemma~\ref{lem:linear-elimination}; fix $\varphi=(1+\sqrt5)/2$
and $\xi^3=5\varphi+3$.
\[
\begin{array}{c|rrrr}
 &R&A&B&C\\\hline
D_5&1&0&1/2&1/2\\
E_6&1/2&1/4&0&0\\
D_6&1&0&1&2\\
D_7&1&0&0&-1\\
E_7&1&0&0&0\\
E_8&1&\xi&(5\varphi+3)/2&-(5\varphi+3)
\end{array}
\]
The eliminated equations and binary Schur forms are:
\[
\begin{array}{c|l|l}
 &\text{right side of }W^2\text{, or }G& S\\\hline
 D_5&(X^2-2)^2&X^2-3T^2\\
 E_6&X^2(X-1)^2(X^2+2X+3)&\tfrac34 X^2-T^2\\
 D_6&(Y+1)(X^2+Y^2-2)&X^2+2T^2\\
 D_7&(Y+1)(X^2+Y^3+Y^2-Y+1)&X^2-T^2\\
 E_7&X(Y^2+(X^2+1)Y+2X^2)&-2XT\\
 E_8&(Y-\varphi)^2(Y+2\varphi+1)+X^3(Y+2)-3\xi X^2&
           3\xi X^2-(15\varphi+5)T^2
\end{array}
\]
The displayed binary forms $S$ are all nondegenerate.
We check the external nonvanishing conditions below.

\paragraph{Singular schemes and interpolation.}
For $W^2=h(X)$ the singular ideal is $(W,\gcd(h,h'))$.
For the three equations $G=LQ$, the nonlinear factor is
smooth: for $D_6$ it is a conic, for $D_7$ the cubic
$Y^3+Y^2-Y+1$ has discriminant $-44$, and for $E_7$
completion of the $Y$-square gives $X^4-6X^2+1$ with
simple roots. Its intersections with $L=0$ are transverse.
The following table records the reduced lexicographic Gr\"obner
bases of $(F_{\rm aff},\partial_1F_{\rm aff},\partial_2F_{\rm aff})$
(first coordinate preceding the second), and the spatial Hessian
determinants. Here $F_{\rm aff}=W^2-h$ in the first two rows
and $G$ in the other three.
\[
\begin{array}{c|l|r|l}
 &\text{singular ideal}&\det\operatorname{Hess}(F_{\rm aff})
    &\text{separating coordinate}\\\hline
D_5&(X^2-2,W)&-32,\ -32&X\\
E_6&(X^2-X,W)&-12,\ -24&X^2\\
D_6&(X^2-1,Y+1)&-4,\ -4&X\\
D_7&(X^2+2,Y+1)&8,\ 8&X\\
E_7&(X,Y^2+Y)&-1,\ -1&Y
\end{array}
\]
In each case the singular scheme is therefore reduced of length two.

In $E_8$, put $H=(Y-\varphi)^2(Y+2\varphi+1)$ and $c=\xi^3=5\varphi+3$.
For $Y\ne-2$, the two $X$-critical sections are $0$
and $2\xi/(Y+2)$, with transverse second derivatives
$\mp6\xi$. Their values are $H$ and
$((Y+2)^2H-4c)/(Y+2)^2$. The identity
\[
 (Y+2)^2H-4c=Y^2(Y+\varphi+2)^2(Y+1-2\varphi)
\]
gives exactly three double zeros and hence ordinary nodes;
$Y=-2$ is not singular. For an algebraic check, set $X=\xi Z_1$: the reduced lexicographic
singular basis
over $\Q(\sqrt5)$ is
\[
 Z_1-1+(\sqrt5-2)(Y^2+Y),\qquad Y(Y-\varphi)(Y+\varphi+2).
\]
Its roots in $(Z_1,Y)$ are $(0,\varphi),(1,0),(-2/\varphi,-\varphi-2)$,
with respective spatial Hessian determinants in $(Z_1,Y)$
\[
 -390-174\sqrt5,\qquad
 -(975+435\sqrt5)/2,\qquad -1950-870\sqrt5.
\]
The affine determinant of their $(Z_1^2,Y)$ coordinates
is $2\varphi-6\ne0$, or $\xi^2(2\varphi-6)$ in $(X^2,Y)$.

At fixed $R$, vary $(A,D_0)$ for $D_5,E_6$ in the
square equation, with $B-C$ fixed. The two value
differentials have independent rows proportional to
$(dX_i^{d-1},1)$. For $D_6,D_7,E_7$ vary $(A,C)$
at fixed $R,B$; the two values of $f_X=2X$ or $Y$
are distinct by the table. For $E_8$ vary $(A,B,C)$
at fixed $R$: the gradient coordinates are $3X^2,2Y$,
with nonzero affine determinant above. Thus in the first five models we may prescribe both
critical values to be zero; for $E_8$ prescribe $(0,0,\delta)$ with small $\delta\ne0$,
first at scale zero and then for small $\epsilon$ by Lemma~\ref{lem:exactlifting}. The calculation at infinity excludes new singularities at scale zero.

\subsection{Weighted charts at infinity and attachment points}\label{app:attachments}
In the unscaled chart $y=1$, eliminate the direction cubic
as $u=\chi(x,v,\epsilon)$ since its $u$-derivative is a unit
at the repeated root. After the exact center substitution,
the divided cubic has unit $U$-coefficient at scale zero.
Away from the special parameter, its holomorphic solution agrees with
$\epsilon^{-d_u}\chi(\epsilon^{d_x}X,\epsilon^{d_v}Y,\epsilon)$.
The series for $\chi$ has no term of weight below $d_u=D$:
a least-weight term of smaller weight would produce a nonzero
polynomial in $X,Y$ times a negative power of $\epsilon$,
contrary to holomorphy on the finite scaled chart.
After substitution into the tangent quadric, Lemma~\ref{lem:weights} gives the analogous lower bound
with $M=D+\kappa$. In the square rows the coordinate
$w'=\chi-v$ has derivative $-2$ in $v$; because $d_u=d_v$,
the scaled coordinate is $W=U-V$ with holomorphic scaled
inverse. Hence the lower bound applies also in $(x,w')$.

At infinity ($\epsilon=0$), the homogeneous initial form restricts
to the highest-weight part of the divided equation, independent of
the interpolation parameters. In the square rows this is
$W^2-X^{2d}$; otherwise it is $Y$ times the weight-$D$
part of $f(X,Y,1)$.
The table gives all root orbits and attachment thicknesses
from Lemma~\ref{lem:exactlifting}; in the first two rows
the second coordinate is $W$, otherwise $Y$.
\[
\begin{array}{c|c|l|l}
 &(a,b)&\text{highest part}&\text{root orbits (thickness)}\\\hline
 D_5&(1,2)&W^2-X^4&\pm1\ (1,1)\\
 E_6&(1,3)&W^2-X^6&\pm1\ (1,1)\\
 D_6&(1,1)&Y(X^2+Y^2)&0,\ \pm i\ (1,1,1)\\
 D_7&(3,2)&Y(X^2+Y^3)&0\ (3),\ Y^3=-1\ (1)\\
 E_7&(1,2)&XY(X^2+Y)&0,-1\ (1,1),\ \text{vertical}\ (2)\\
 E_8&(2,3)&Y(X^3+Y^2)&0\ (2),\ Y^2=-1\ (1)
\end{array}
\]
Root coordinates are ratios in the $X$-chart of the cyclic
cover. The nonzero roots in $D_7,E_8$ each form one free
orbit. All roots are simple, including the vertical root of
$X(X^2+1)$ in the $Y$-chart of $E_7$. Thus each attachment
$uv=\epsilon^m$ is smooth for $\epsilon\ne0$.
Interpolation leaves the root orbits and thicknesses unchanged.
In $E_8$ the compact weighted exceptional curve is smooth away
from the three affine Morse nodes. Properness and uniqueness of
the critical sections exclude new singularities under small
variations at scale zero, allowing us to choose $\delta\ne0$.

In the cases $D_5,D_6,D_7$, the separate simple crossing
$[x:y]=[1:0]$ must also be smoothed. The center moves
to leading order $R\epsilon^\kappa$ in the $y$-direction,
$R=1$. All other center coordinates have higher order;
the least Gauss gradient exponent
$D+2\kappa-\max d_i$ is greater than $\kappa$ in
these rows. Eliminating the cubic at the simple root leaves the central
equation $uv=0$, with vanishing spatial derivative. The leading
critical value is therefore given by the $y$-polar of $g=x^2y$,
a nonzero multiple of $\epsilon^\kappa$. Motion of the eliminated
coordinate and tangent lift contributes only higher terms.
Thus the crossing smooths on the punctured arc.

\subsection{Crossing coordinates at distinct intersections}\label{sec:D4}

In the coefficient space of $(2,d)$ intersections in $\Pj^3$, at a rank-two quadric with
$d\ge3$ simple roots on its factor line, the Schur entries $M$ are independent transverse
coordinates to rank two.
At each crossing eliminate the second equation in the factor-line coordinate and continue
the Morse value $\tau_i$. All these values vanish when $M=0$, so
$\tau=A(q,c)M$ in the local analytic ring. The rows of
$A(0)$ are evaluations of binary quadratics at the roots,
up to units, by the critical-value rule. Any three are
independent. Imposing $\tau_1=\tau_2=0$ and inverting the first three rows gives $M=hM_*$ with $h=\tau_3$.
The central $M_*$ is a nonzero quadratic with two distinct
zeros, hence nondegenerate. The identity persists under holomorphic substitution.

For $D_4$, on the radical of $uv$ the differential of
$\tau_i$ in a center direction $v$ is $D_vg(r_i)$
up to a unit: the Gauss differential and the spatial
derivative of $uv$ vanish there. The nonzero gradients
of the binary cubic at distinct simple roots annihilate
their respective position lines by Euler, so two are
independent. Thus the two retained values define a smooth
surface $S$ of centers transverse to the radical.
If $h$ vanished identically, the equality $M=hM_*$ would imply that $S$ is contained in the
rank-at-most-four Hessian locus, of local
dimension one at our point in $X^\circ$ by
Lemma~\ref{lem:rankfourdim}. Hence $h\ne0$ on a nonempty
open, giving a smooth direction quadric and exactly the
two retained crossings locally; external singularities
are handled below.

\subsection{External smoothing parameters}\label{sec:ext}

We normalize the Gauss gradient by dividing by its unit $w$-coefficient.
For repeated-root rows $d_u=\max d_i$; Lemma~\ref{lem:weights}
gives hyperplane motion of order $\ge m=D+2\kappa-d_u>0$.
At the placed $u$-axis, the leading evaluation is the
$U$-derivative of $UV+UT^2+f$ at the scaled center.
Lemma~\ref{lem:externalcompare} gives, up to a unit,
\[
 \epsilon^{-m}b_{\rm ext}=B+R^2+O(\epsilon).
\]
At the opposite external axis in $D_5,E_6$ it gives
$C+R^2$ instead, since $d_v=d_u$ and $f_V=T^2$.
These constants are nonzero at the tabulated centers and
remain so after small exact prescriptions. The order-$m$
criterion smooths nodes and cusps, irrespective of lower-order
motion of the center.

For $D_4$, the tangent space of the retained-value surface
is complementary to the radical of $uv$. There the Gauss
differential is the polar of $uv$. The external evaluations are
nonzero opposite-axis linear functionals, independent when both
occur. A general arc avoiding the zero locus of the third crossing
value has nonzero order-one evaluations, so the same criterion
smooths the external singularities.
\bigskip
\bigskip

{\noindent\textbf{Funding}}
\medskip

This work was supported by the Fundamental Research Funds of Shandong University
under Grant No.~11140075614046, the Future Program for Young Scholars of Shandong University under Grant No.~11140089964236, and the National Natural Science Foundation of China under Grant Nos.~11601276 and 11771426.
\bigskip
\bigskip

{\noindent\textbf{Acknowledgments}}
\medskip

The author would like to express sincere gratitude to Professors Baohua Fu and Kejian Xu for their constant encouragement and support.
\bigskip
\bigskip

{\noindent\textbf{Declaration of AI Use.}} The author used ChatGPT (OpenAI) to assist with language editing and preliminary mathematical discussions. All mathematical statements and proofs were independently verified by the author, who takes full responsibility for the manuscript.

\bigskip
{\small

\noindent
{\bf Ze Xu}\\ School of Mathematics, Shandong University, 27 South Shanda Road, Jinan, Shandong 250100, P. R. China\\
{\bf Email: xuze@sdu.edu.cn}

}

\bigskip
\bigskip

\begin{thebibliography}{99}
\bigskip
\bibitem{AK} A. B. Altman and S. L. Kleiman, \emph{Foundations of the theory of Fano schemes}, Compos. Math. \textbf{34} (1977), no.~1, 3--47.

\bibitem{AmerikNonpreper} E. Amerik, \emph{Existence of non-preperiodic
algebraic points for a rational self-map of infinite order},
Math. Res. Lett. \textbf{18} (2011), 251--256.

\bibitem{ABR} E. Amerik, F. Bogomolov and M. Rovinsky,
\emph{Remarks on endomorphisms and rational points},
Compos. Math. \textbf{147} (2011), no.~6, 1819--1842.

\bibitem{AC} E. Amerik and F. Campana,
\emph{Fibrations m\'eromorphes sur certaines vari\'et\'es \`a fibr\'e canonique trivial},
Pure Appl. Math. Q. \textbf{4} (2008), no.~2, 509--545.

\bibitem{AC00} E. Amerik and F. Campana,
\emph{On algebraically coisotropic submanifolds of holomorphic symplectic manifolds},
\'Epijournal G\'eom. Alg\'ebrique, Special volume in honour of C. Voisin (2023), Art.~11.

\bibitem{AV} E. Amerik and C. Voisin, \emph{Potential density of rational points on the variety of lines of a cubic fourfold}, Duke Math. J. \textbf{145} (2008), no.~2, 379--408.

\bibitem{BD} A. Beauville and R. Donagi, \emph{La vari\'et\'e des droites d'une hypersurface cubique de dimension 4}, C. R. Acad. Sci. Paris S\'er. I Math. \textbf{301} (1985), no.~14, 703--706.

\bibitem{BTK3} F. Bogomolov and Y. Tschinkel,
\emph{Density of rational points on elliptic K3 surfaces},
Asian J. Math. \textbf{4} (2000), no.~2, 351--368.

\bibitem{Boucksom} S. Boucksom, \emph{Divisorial Zariski decompositions on compact complex manifolds}, Ann. Sci. \'Ecole Norm. Sup. (4) \textbf{37} (2004), 45--76.

\bibitem{BFP} D. Bricalli, F. F. Favale and G. P. Pirola,
\emph{On the irreducibility of Hessian loci of cubic hypersurfaces},
Forum Math. Sigma \textbf{13} (2025), e80.

\bibitem{CampanaSpecial} F. Campana,
\emph{Orbifolds, special varieties and classification theory},
Ann. Inst. Fourier \textbf{54} (2004), no.~3, 499--630.

\bibitem{Cassels} J. W. S. Cassels, \emph{An embedding theorem for
fields}, Bull. Austral. Math. Soc. \textbf{14} (1976), 193--198.

\bibitem{EngelMauri} P. Engel and M. Mauri, \emph{Hyperk\"ahler SYZ conjecture},
preprint, \href{https://arxiv.org/abs/2610.12277v2}{arXiv:2610.12277v2} (2026).

\bibitem{FW} G. Faltings and G. W\"ustholz (eds.),
\emph{Rational Points}, 3rd ed., Aspects of Mathematics, vol.~6,
Vieweg, 1992, Chapter~VI (G. Faltings, \emph{Complements to Mordell}).

\bibitem{FJ} M. D. Fried and M. Jarden, \emph{Field Arithmetic}, 3rd ed., Ergebnisse der Mathematik und ihrer Grenzgebiete (3), vol.~11, Springer, Berlin, 2008.

\bibitem{GeyerJarden} W. D. Geyer and M. Jarden,
\emph{Fields with the density property}, J. Algebra \textbf{35} (1975),
178--189.

\bibitem{Gong} T. Gong, \emph{On potential density of rational points on hyperk\"ahler varieties},
preprint, \href{https://arxiv.org/abs/2611.00311}{arXiv:2611.00311} (2026).

\bibitem{GLS} G.-M. Greuel, C. Lossen and E. Shustin, \emph{Introduction to Singularities and Deformations}, Springer Monographs in Mathematics, Springer, 2007.

\bibitem{GHJX} D. Gvirtz-Chen, Z. Huang, Z. Ji and J. Xie,
\emph{Rational points on loxodromic K3 surfaces and complex dynamics},
preprint, \href{https://arxiv.org/abs/2611.04210}{arXiv:2611.04210} (2026).

\bibitem{HarrisTu} J. Harris and L. W. Tu, \emph{On symmetric and skew-symmetric determinantal varieties}, Topology \textbf{23} (1984), 71--84.

\bibitem{HartshorneAG} R. Hartshorne, \emph{Algebraic Geometry}, Graduate Texts in Mathematics \textbf{52}, Springer, 1977.

\bibitem{HassettStable} B. Hassett, \emph{Local stable reduction of plane curve singularities},
J. Reine Angew. Math. \textbf{520} (2000), 169--194.

\bibitem{HTSymmetric} B. Hassett and Y. Tschinkel,
\emph{Abelian fibrations and rational points on symmetric products},
Internat. J. Math. \textbf{11} (2000), no.~9, 1163--1176.

\bibitem{HTFlops} B. Hassett and Y. Tschinkel,
\emph{Flops on holomorphic symplectic fourfolds and determinantal cubic hypersurfaces},
J. Inst. Math. Jussieu \textbf{9} (2010), no.~1, 125--153.

\bibitem{HuybrechtsK3} D. Huybrechts,
\emph{Lectures on K3 Surfaces}, Cambridge Studies in Advanced Mathematics
\textbf{158}, Cambridge University Press, Cambridge, 2016.

\bibitem{LaiNakahara} K.-W. Lai and M. Nakahara, \emph{Uniform potential density for rational points on algebraic groups and elliptic K3 surfaces}, Int. Math. Res. Not. IMRN (2022), no.~23, 18541--18588.

\bibitem{MacriStellari} E. Macr\'i and P. Stellari,
\emph{Fano varieties of cubic fourfolds containing a plane},
Math. Ann. \textbf{354} (2012), no.~3, 1147--1176.

\bibitem{MatsushitaZhang} D. Matsushita and D.-Q. Zhang, \emph{Zariski F-decomposition and Lagrangian fibration on hyperk\"ahler manifolds}, Math. Res. Lett. \textbf{20} (2013), 951--959.

\bibitem{NO} D. Nesterov and G. Oberdieck,
\emph{Elliptic curves in hyper-K\"ahler varieties},
Int. Math. Res. Not. IMRN (2021), no.~4, 2962--2990.

\bibitem{Poonen} B. Poonen,
\emph{$p$-adic interpolation of iterates},
Bull. Lond. Math. Soc. \textbf{46} (2014), 525--527.

\bibitem{Riess} U. Rie\ss, \emph{Base divisors of big and nef
line bundles on irreducible symplectic varieties},
Ann. Inst. Fourier \textbf{73} (2023), no.~2, 609--633.

\bibitem{SerreMW} J.-P. Serre, \emph{Lectures on the Mordell--Weil Theorem},
Aspects of Mathematics, vol.~15, Vieweg, Braunschweig/Wiesbaden, 1989.

\bibitem{Stacks} The Stacks Project Authors, \emph{The Stacks Project}: \href{https://stacks.math.columbia.edu/tag/07Z7}{Tag 07Z7} (Fitting ideals) and \href{https://stacks.math.columbia.edu/tag/0CBY}{Tag 0CBY} (\'etale local structure of nodal families).

\bibitem{Stagliano} G. Staglianò, \emph{A package for computations with classical resultants}, J. Softw. Algebra Geom. \textbf{8} (2018), 21--30.

\bibitem{Vik} S. Viktorova, \emph{On the classification of singular cubic threefolds}, Trans. Amer. Math. Soc. \textbf{379} (2026), 157--193.

\bibitem{VoisinK} C. Voisin,
\emph{Intrinsic pseudo-volume forms and $K$-correspondences},
in \emph{The Fano Conference}, Universit\`a di Torino, Turin, 2004,
761--792.

\bibitem{VoisinCoisotropic} C. Voisin,
\emph{Remarks and questions on coisotropic subvarieties and $0$-cycles of hyper-K\"ahler varieties},
in \emph{K3 Surfaces and Their Moduli}, Progr. Math. \textbf{315},
Birkh\"auser/Springer, 2016, 365--399.

\bibitem{XuKummer} Z. Xu,
\emph{Potential Hilbert property for generalized Kummer varieties},
preprint, \href{https://arxiv.org/abs/2612.39125}{arXiv:2612.39125} (2026).

\end{thebibliography}
\end{document}